%% file: main.tex
\documentclass{amsart}
\usepackage[utf8]{inputenc}
\usepackage[T1]{fontenc}
\usepackage{lmodern}

\usepackage{amsfonts,amsthm,amsmath,amssymb,mathtools,csquotes}
\usepackage{mathrsfs,afterpage,bbm,mdframed}
\usepackage{stix}
\usepackage{epigraph,stmaryrd,xcolor,enumerate}
\usepackage{lipsum}
\usepackage[activate={true,nocompatibility},nopatch=footnote,tracking=true,kerning=true,factor=1100,stretch=10,shrink=10]{microtype}
\microtypecontext{spacing=nonfrench}

\usepackage{tikz,tikz-cd,float,caption,subcaption,graphicx,adjustbox}
\definecolor{pastelred}{rgb}{1.0, 0.41, 0.38}
\definecolor{pastelviolet}{rgb}{0.8, 0.6, 0.79}
\definecolor{pastelgreen}{rgb}{0.47, 0.87, 0.47}
\definecolor{pastelblue}{rgb}{0.47, 0.62, 0.8}
\usepackage{quiver}
\usepackage{bussproofs}

\usetikzlibrary{decorations.pathmorphing}
\usetikzlibrary{calc}
\usetikzlibrary{arrows.meta,decorations.markings}

\usepackage[
style=alphabetic,
sorting=ynt,
maxbibnames=99,
giveninits=true
]{biblatex}

\usepackage[english]{babel}
\usepackage[pdfa]{hyperref}
\usepackage{subfiles}

\newif\ifshowchanges
\showchangesfalse
\definecolor{revisionblue}{RGB}{0,66,196}
\newcommand{\revcolor}{\ifshowchanges\color{revisionblue}\fi}
\DeclareRobustCommand{\rev}[1]{{\revcolor #1}}
\newcommand{\restr}[2]{\left.#1\right|_{#2}}
\newcommand\set[1]{\left\{ #1 \right\}}
\newcommand\shet[1]{\llbracket #1\rrbracket}

\numberwithin{equation}{subsection}

\newtheorem{theorem}[equation]{Theorem}
\newtheorem{proposition}[equation]{Proposition}
\newtheorem{definition}[equation]{Definition}

\newtheorem{lemma}[equation]{Lemma}
\newtheorem{corollary}[equation]{Corollary}

\newtheorem*{remark}{Remark}

\DeclareMathOperator{\R}{\mathbb{R}}
\DeclareMathOperator{\N}{\mathbb{N}}
\DeclareMathOperator{\C}{\mathcal{C}}
\DeclareMathOperator{\Pp}{\mathcal{P}}
\DeclareMathOperator{\Ll}{\mathcal{L}}
\let \b\relax
\DeclareMathOperator{\b}{\Box}
\let \d\relax
\DeclareMathOperator{\d}{\Diamond}
\DeclareMathOperator{\Sub}{Sub}
\DeclareMathOperator{\RelInt}{RelInt}
\DeclareMathOperator{\Cl}{Cl}
\DeclareMathOperator{\Int}{Int}
\DeclareMathOperator{\Tr}{Triang}
\DeclareMathOperator{\Log}{\textbf{Log}}
\DeclareMathOperator{\Pol}{\textbf{Pol}}
\DeclareMathOperator{\Plhdr}{\textbf{Plhdr}}

\tikzset{
  uptail/.tip={Circle[open,length=4.4pt,width=4.4pt,line width=0.45pt]},
  uphead/.tip={To[length=1.6pt,width=4pt,line width=0.45pt]},
  uphead2/.tip={uphead[]uphead[]},
  midbar/.style={postaction={decorate},decoration={markings,mark=at position 0.5 with {\draw[-,line width=0.45pt](0,-2.4pt)--(0,2.4pt);}}},
  upred arrow/.style={line width=0.45pt,{uptail}-{uphead2}},
  fupred arrow/.style={line width=0.45pt,-{uphead2},shorten <=4.4pt,
     decorate,decoration={snake,amplitude=0.9pt,segment length=4pt,pre length=0.8pt,post length=2.6pt},
     postaction={draw=none,decorate,decoration={markings,mark=at position 0 with {\draw[line width=0.45pt,fill=white] (2.2pt,0) circle (2.2pt);}}}},
}
\tikzcdset{
  upred/.style={line width=0.45pt,{uptail}-{uphead2}},
  fupred/.style={fupred arrow},
}
\DeclareRobustCommand{\upred}{\mathrel{\tikz[baseline=-0.55ex]\draw[upred arrow](0,0)--(1.8em,0);}}
\DeclareRobustCommand{\fupred}{\mathrel{\tikz[baseline=-0.55ex]\draw[fupred arrow](0,0)--(2.1em,0);}}

\title{A class definability theorem for Compact Polyhedra}
\author{D.
Gabelaia \and F.
Tognetti}

\begin{document}
\begin{abstract}
    Modal logic is most commonly interpreted over Kripke frames,
    but it also admits a polyhedral semantics, in which formulas of the logic
    $S4.\text{Grz}$ are evaluated on compact polyhedra,
    with the diamond modality read as the topological closure.
    This semantics is compatible with the classical relational semantics:
    any triangulation of a polyhedron induces a finite poset,
    its face poset, and the downward closed subposets correspond to
    \rev{closed polyhedral subsets that are unions of faces of that triangulation.}

    We utilize a version of the Goldblatt-Thomason theorem for finite transitive frames,
    which characterizes the classes \rev{modally definable within this setting} as exactly those
    closed under finite disjoint unions, generated subframes, and p-morphic images.
    We transfer this characterization to the polyhedral setting.
    \rev{An open polyhedral subset of a compact polyhedron need not be compact,}
    so the classical closure conditions cannot be used directly.
    We replace them with a weaker notion, the \textbf{face up-reduction},
    defined using the upper Alexandrov topology on face posets.
     Our main result shows that a class of compact polyhedra is modally definable
     if and only if it is closed under finite disjoint unions and face up-reductions.
\end{abstract}
\maketitle
{\small\tableofcontents}
\clearpage
\include{Sections/intro}
\include{Sections/1}
\include{Sections/2}
\include{Sections/3}
\include{Sections/4}
\include{Sections/5}
{\revcolor
\section*{Declaration of AI usage}
The authors have used large language models, such as Claude and ChatGPT, to aid the production of certain counterexamples and to polish the writing in Sections 4-5.
The intellectual content of the paper is entirely of our own production.}

\printbibliography
\end{document}

%% file: Sections/intro.tex
\section*{Introduction}

Modal logic is most commonly interpreted over Kripke frames,
but it also admits a variety of spatial semantics,
in which formulas are read as denoting
regions of a topological or geometric space.
One of the earliest results of this kind is the McKinsey--Tarski
interpretation of $S4$ over arbitrary topological spaces,
with the diamond modality read as topological closure.
A natural question in this line of work is \rev{what shape do the  results
of the classical model theory of modal logic take in this new semantics}.

\rev{The Goldblatt--Thomason theorem is a cornerstone of correspondence theory.
Let $\C$ be a class of Kripke frames closed under ultrapowers, as is the case for every elementary class.
Then $\C$ is modally definable if and only if it is closed under arbitrary disjoint unions,
generated subframes and p-morphic images, and reflects ultrafilter extensions
\cite[Theorems~3.19 and~5.54]{Blackburn_Rijke_Venema_2001}.}
This result gives a purely semantic,
structural characterization of the classes of frames
that can be picked out by a set of modal formulas,
and analogues of it have since been sought
in other semantics for modal logic.
In the topological setting, ten Cate, Gabelaia and Sustretov
obtained such an analogue for modal languages
interpreted over topological spaces \cite{TENCATE},
building on earlier work on modal definability in topology
\cite{Gabelaia2001ModalDI}.

More recently, {attention has turned to polyhedral semantics,
an intermediate case between the relational and the topological semantics,}
in which formulas are evaluated on \rev{polyhedral subsets of a (compact) polyhedron}, with the diamond of a formula
interpreted as the closure of the polyhedral subset to which the formula evaluates.
This semantics was first developed systematically
by Bezhanishvili, Marra, McNeill and Pedrini \cite{BezhanishviliMarraMcNeillPedrini2018}
for the intuitionistic language, and in \cite{GabelaiaEtAl2018} for the modal language;
it was further developed by Adam-Day \cite{AdamDay2019},
Adam-Day, Bezhanishvili, Gabelaia and Marra \cite{AdamDayEtAl2021,AdamDayEtAl2023},
Dekker \cite{Dekker} and Kreuzer \cite{Kreuzer2026}.
It is also closely tied to applications in spatial
and geometric model checking \cite{DBLP}.

{In this paper we ask whether a Goldblatt-Thomason-type theorem
holds for compact polyhedra.
The classical statement cannot be transported directly
through the correspondence, since compact polyhedra do not admit generated polyhedral subsets
in the naive sense: the polyhedral realization of a
generated subframe is an open polyhedral subset, which in general is not
compact.
Moreover, it is not obvious how to formulate p-morphisms in this setting.

Our main contribution is a reformulation of the closure conditions for compact polyhedra,
together with a proof that it characterizes modal definability.}
We introduce the notion of a \textbf{face up-reduction}
between compact polyhedra:
a partial map into the face poset of a triangulation of the target polyhedron,
defined on an open polyhedral subset, required to be open, continuous and surjective
with respect to the upper Alexandrov topology, and to have polyhedral fibers.
Face up-reductions play the role that p-morphic images
of generated subframes play classically.
Our central result, Theorem \ref{GTKP} (GTKP),
states that a class of compact polyhedra is modally definable
if and only if it is closed under finite disjoint unions and
face up-reductions.

\rev{Following \cite{Dekker}, we study how p-morphisms between face posets behave under subdivision.
We use simultaneous triangulation of finitely many polyhedral subsets \cite{PLTopology}
and the fact that a suitable finite sequence of stellar subdivisions of one triangulation
refines any given second triangulation of the same polyhedron
\cite[Lemma~4, p.~8]{Zeeman} (see also \cite{AdiprasitoPak}).
These results allow us to pass from one triangulation of the target of a face up-reduction to another.}

The paper is organized as follows:
\begin{itemize}
    \item Section 1 collects the preliminaries: polyhedra and polyhedral subsets,
face posets and their upper Alexandrov topology (together with the subdivision lemmas used throughout the paper),
polyhedral semantics and its connection to the relational semantics of $S4.\text{Grz}$,
and the classical Goldblatt-Thomason theorem and
the Jankov-Fine axiomatization in the form we will need.
    \item Section 2 introduces face up-reductions and shows
that they do not depend on the choice of triangulation.
    \item Section 3 proves our main theorem,
along with a corollary for polyhedral up-reductions.
    \item \rev{Section~\ref{sec:applications} applies the main theorem to obtain various definability and non-definability results having to do with dimension, purity and embeddability, it also classifies the modally
definable classes of graphs and relates PL-manifolds to convex polyhedra.}
    \item \rev{Section~\ref{sec:open} discusses the distinction between face
and polyhedral up-reductions, extensions beyond compact polyhedra
and more expressive languages.}
\end{itemize}

%% file: Sections/1.tex
\section{Preliminaries}\label{sec:prelim}

We are interested in compact polyhedra.
{Our approach uses both the geometric and the combinatorial description of these objects,
and simplicial complexes connect the two.}

Polyhedra are ``triangulable'' geometric objects, that is,
subsets of some euclidean space that can be expressed
as a union of simplices, much in the same way that any polygon can be expressed as a union of triangles.

\subsection{Polyhedra and polyhedral subsets}\label{subsec:polyhedra}
A simplex is the generalization of a triangle in arbitrary dimension.
It is obtained by
taking points in general position and taking their convex combinations, i.e.
the minimal convex subset containing all of the points.

This admits an explicit description:
\begin{definition}[Simplex]\label{simplex}
    Fix a set of \textbf{vertices} $V\subseteq\R^n$ (for some $n\in \N$).
    For vertices $v_0,\dots,v_k\in V$ in general position (i.e., affinely independent), we say that
    \[\sigma=\set{\sum_{i=0}^k \alpha_i v_i\ |\ \alpha_i\in[0,1],\ \sum\alpha_i=1, v_i\in V}\]
    is a \textbf{face} or \textbf{simplex} on $v_0,\dots,v_k$ of \textbf{dimension} $k$, written $\dim(\sigma)=k$.

    For a face $\sigma$ on $v_0,\dots,v_k$,
    a face whose support is a subset of these vertices is called a \textbf{subface} or \textbf{subsimplex}.

    We call $\RelInt(\sigma)$ the \textbf{relative interior} of a face $\sigma$,
    the topological interior of the set in the smallest affine subspace of $\R^n$ containing it:
    \[\RelInt(\sigma)=\set{\sum_{i=0}^k \alpha_i v_i\ |\ \alpha_i\in(0,1],\ \sum\alpha_i=1}.\]
\end{definition}
For a subset $A$ of a topological space we write $\Cl(A)$ and $\Int(A)$ for its closure and interior;
for $A\subseteq P$ with $P$ a polyhedron, these are taken in $P$.

We now define an intermediate step: We need a concept that resembles a polyhedron, but whose data
keeps track of the presence of all simplices.
\begin{definition}[Simplicial complex]
    A \textbf{simplicial complex} is a pair $K=(V,\Sigma)$ where $V\subseteq \R^n$ is a set of vertices and $\Sigma$ is a set of simplices with vertices in $V$ such that
    \begin{itemize}
        \item if $\sigma\in \Sigma$ and $\sigma'$ is a subsimplex of $\sigma$, then $\sigma'\in\Sigma$;
        \item {if $\sigma,\tau\in\Sigma$ and $\sigma\cap\tau\neq\emptyset$, then $\sigma\cap\tau$ is a subsimplex of both $\sigma$ and $\tau$.}
    \end{itemize}
    \rev{We require $V$ to consist exactly of the vertices of the simplices in $\Sigma$.}
    \rev{For a nonempty finite complex $K=(V,\Sigma)$,}
    we say that $\dim(K)=\max_{\sigma\in \Sigma}(\dim(\sigma))$.
\end{definition}
 {It follows that the relative interiors of distinct simplices of $K$ are disjoint (see \cite[Ch.~2]{PLTopology}).}
Our goal is to study \textbf{compact} polyhedra,
hence we will suppose that our set of simplices $\Sigma$ is \textbf{finite}.

Since simplicial complexes are ``polyhedra with extra structure'',
we can forget this extra structure to define
a polyhedron:

\begin{definition}[Polyhedron]\label{Polyhedron}
    Let $K=(V,\Sigma)$ be a simplicial complex.
    We call
    \[|K|=\bigcup_{\sigma\in\Sigma}\sigma=\bigsqcup_{\sigma\in\Sigma}\RelInt(\sigma)\]
    the \textbf{realization} of $K$\rev{, also called the \textbf{polyhedron} associated to $K$ when $K$ is nonempty.}

    We say that a nonempty set $P\subseteq \R^n$ is a \textbf{polyhedron} if there exists a simplicial complex $K$ such that $P=|K|$.\footnote{The empty set is a polyhedral subset of every polyhedron (take $\Sigma'=\emptyset$ below), but it is not itself a polyhedron.}
    In that case the \textbf{dimension} of $P$ is by definition the dimension of $K$.

    We say that $U\subseteq P$ is a \textbf{polyhedral subset} of $P$ if there exists a $K=(V,\Sigma)$ such that
    $P=|K|=\bigsqcup_{\sigma\in\Sigma}\RelInt(\sigma)$ and there exists a subset $\Sigma'\subseteq \Sigma$ such that
    $U=\bigsqcup_{\sigma\in\Sigma'}\RelInt(\sigma)$.
    We denote by $\Sub(P)$ the set of polyhedral subsets of $P$.
\end{definition}
Whenever $\Sigma$ is finite, $|K|$ is a finite union of simplices, each of which is compact, hence $|K|$ is compact.
\begin{proposition}
    The dimension of a polyhedron is well-defined.
\end{proposition}
\begin{proof}
    \cite{PLTopology}
\end{proof}
Note that a polyhedral subset need not be closed, so in general it is not itself a polyhedron.

Note \rev{further} that a simplicial complex determines a unique polyhedron,
but the converse fails: a polyhedron may be realized by several different simplicial complexes.
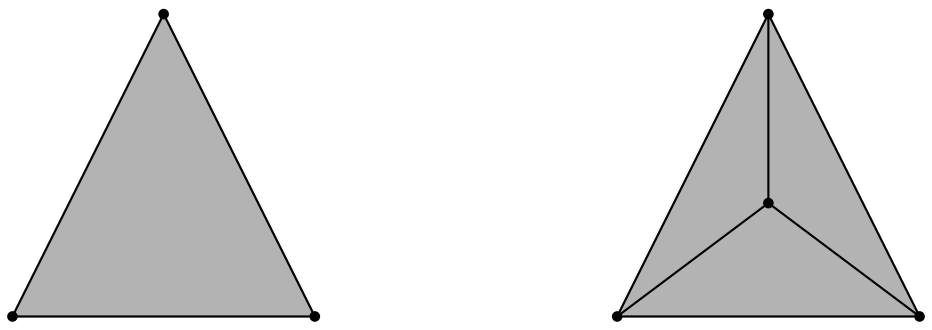
\begin{figure}[H]
    \centering

    \begin{tikzpicture}[scale=1]
  \coordinate (A) at (0.00, 0.00);
  \coordinate (B) at (1.00, 2.00);
  \coordinate (C) at (2.00, 0.00);
  \coordinate (D) at (4.00, 0.00);
  \coordinate (E) at (5.00, 2.00);
  \coordinate (F) at (6.00, 0.00);
  \coordinate (G) at (5.00, 0.75);

  \draw (A) -- (B) -- (C) -- cycle;
  \draw (D) -- (E) -- (F) -- cycle;
  \draw[fill,opacity=0.3] (A) -- (B) -- (C) -- cycle;
  \draw[fill,opacity=0.3] (D) -- (E) -- (F) -- cycle;
  \draw (G) -- (E);
  \draw (D) -- (G);
  \draw (F) -- (G);
  \fill[black] (A) circle (1pt);
  \fill[black] (B) circle (1pt);
  \fill[black] (C) circle (1pt);
  \fill[black] (D) circle (1pt);
  \fill[black] (E) circle (1pt);
  \fill[black] (F) circle (1pt);
  \fill[black] (G) circle (1pt);
\end{tikzpicture}
\caption{Two possible simplicial complexes associated to a triangle.}
\end{figure}
In the picture above, the two polyhedra are clearly the same (a triangle),
but the complex on the left has a single face of dimension $2$,
while the complex on the right has three such faces.
\begin{definition}[Triangulation]
    Let $P$ be a polyhedron in $\R^n$.
    A simplicial complex $K$ such that $|K|=P$ is called a \textbf{triangulation} of $P$.

    The set of triangulations of a given polyhedron is denoted $\Tr(P)$
\end{definition}
\begin{definition}[Subdivision]
    Let $K$ be a triangulation of a polyhedron $P$:

    We say that $K'$ is a \textbf{subdivision} of $K$ if
    \begin{itemize}
        \item $K'$ triangulates $P$,
        \item Every vertex of $K$ is a vertex of $K'$, and
        \item Every simplex of $K$ is a union of simplices of $K'$.
    \end{itemize}
\end{definition}

We will need a triangulation that triangulates finitely many polyhedral subsets at once.
\begin{lemma}[Simultaneous triangulation]\label{simtriang}
    Let $P$ be a compact polyhedron and
    $U_1,\dots,U_m$ be polyhedral subsets of $P$.
    Then there exists a triangulation $K$ of $P$
    such that every $U_i$ is a union of relative interiors of faces of $K$.
\end{lemma}
\begin{proof}
    By definition, each $U_i$ is a union of relative interiors of faces of some triangulation $K_i$ of $P$.

    Finitely many triangulations of the same compact polyhedron admit a common subdivision $K$ (see \cite{PLTopology}),
    and the relative interior of each face of $K_i$ is a union of relative interiors of faces of any subdivision of $K_i$.
\end{proof}
\begin{figure}[H]
    \centering
    \begin{tikzpicture}[scale=1]
  \coordinate (A) at (0.00, 0.00);
  \coordinate (B) at (0.00, 3.00);
  \coordinate (C) at (3.00, 3.00);
  \coordinate (D) at (3.00, 0.00);
  \coordinate (E) at (1.00, 1.00);
  \coordinate (F) at (2.00, 2.00);
  \coordinate (G) at (2.00, 1.00);
  \coordinate (H) at (6.02, -0.02);
  \coordinate (I) at (6.02, 2.98);
  \coordinate (J) at (9.02, 2.98);
  \coordinate (K) at (9.02, -0.02);
  \coordinate (L) at (7.02, 0.98);
  \coordinate (M) at (8.02, 1.98);
  \coordinate (N) at (8.02, 0.98);

  \draw (A) -- (B) -- (C) -- (D) -- cycle;
  \draw[fill, opacity=0.3] (A) -- (B) -- (C) -- (D) -- cycle;
  \draw (E) -- (F) -- (G) -- cycle;
  \draw[red,fill, opacity=0.3] (E) -- (F) -- (G) -- cycle;
  \draw (H) -- (I) -- (J) -- (K) -- cycle;
  \draw[fill, opacity=0.3] (H) -- (I) -- (J) -- (K) -- cycle;
  \draw (L) -- (M) -- (N) -- cycle;
  \draw[red,fill, opacity=0.3]  (L) -- (M) -- (N) -- cycle;
  \draw (H) -- (L);
  \draw (L) -- (K);
  \draw (N) -- (K);
  \draw (N) -- (J);
  \draw (M) -- (J);
  \draw (M) -- (I);
  \draw (L) -- (I);
  \fill[black] (A) circle (1pt);
  \fill[black] (B) circle (1pt);
  \fill[black] (C) circle (1pt);
  \fill[black] (D) circle (1pt);
  \fill[black] (E) circle (1pt);
  \fill[black] (F) circle (1pt);
  \fill[black] (G) circle (1pt);
  \fill[black] (H) circle (1pt);
  \fill[black] (I) circle (1pt);
  \fill[black] (J) circle (1pt);
  \fill[black] (K) circle (1pt);
  \fill[black] (L) circle (1pt);
  \fill[black] (M) circle (1pt);
  \fill[black] (N) circle (1pt);
\end{tikzpicture}
\caption{An illustration of the lemma above}
\end{figure}
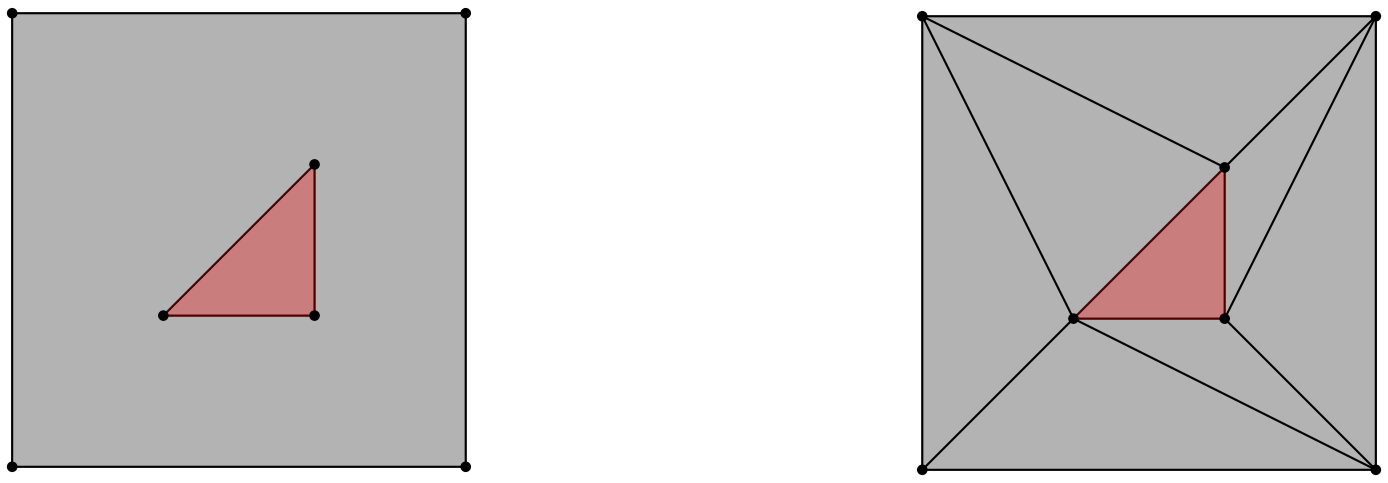
\begin{proposition}\label{subBA}
    {Let $P$ be a compact polyhedron.
    Then $\Sub(P)$ is a Boolean subalgebra of $\Pp(P)$.}
\end{proposition}
\begin{proof}
    {Taking $\Sigma'=\emptyset$ and $\Sigma'=\Sigma$ in Definition \ref{Polyhedron} shows $\emptyset,P\in\Sub(P)$.
    Let $U,W\in\Sub(P)$. By Lemma \ref{simtriang} there is a triangulation $K=(V,\Sigma)$ of $P$
    and subsets $S,T\subseteq\Sigma$ such that $U=\bigsqcup_{\sigma\in S}\RelInt(\sigma)$ and $W=\bigsqcup_{\sigma\in T}\RelInt(\sigma)$.
    Since $P=\bigsqcup_{\sigma\in\Sigma}\RelInt(\sigma)$ is a disjoint union,
    \[U\cup W=\bigsqcup_{\sigma\in S\cup T}\RelInt(\sigma)\quad\text{and}\quad P\setminus U=\bigsqcup_{\sigma\in\Sigma\setminus S}\RelInt(\sigma),\]
    so both are polyhedral subsets of $P$.}
\end{proof}

{This leads to two notions of maps between polyhedra: simplicial maps, which are affine on the simplices (Definition \ref{simplex}) of a fixed pair of triangulations,
and the more general PL maps, which are simplicial with respect to some pair of triangulations.}

\begin{definition}[Simplicial map, PL map]\label{simpmap}
    Let $K=(V,\Sigma),K'=(V',\Sigma')$ be two simplicial complexes.

    A map $f:|K|\to|K'|$ is called a \textbf{simplicial map} from $K$ to $K'$ if
    \begin{itemize}
        \item for any vertex $v\in V$, $f(v)$ is a vertex in $V'$;
        \item for any simplex $\sigma\in\Sigma$ on $v_0,\dots,v_k$,
        the image $f_{\to}(\sigma)$\footnote{Notation: if $f:X\to Y$ is a map, we denote $f_\to:\Pp(X)\to\Pp(Y)$ its image and $f^\gets:\Pp(Y)\to\Pp(X)$ its preimage}
        is the simplex of $\Sigma'$ on the (not necessarily distinct) vertices $f(v_0),\dots,f(v_k)$;
        \item $f$ is affine on each simplex, i.e.\ $f(\sum_{i=0}^k\alpha_iv_i)=\sum_{i=0}^k\alpha_if(v_i)$.
    \end{itemize}

    A map $f:P\to Q$ between polyhedra is \textbf{PL} (\textbf{piecewise linear})
    if there exist triangulations $K$ of $P$ and $K'$ of $Q$ such that $f$ is a simplicial map from $K$ to $K'$.
    A \textbf{PL-homeomorphism} is a PL bijection whose inverse is PL.
\end{definition}
Every simplicial map from $K$ to $K'$ is a PL map $|K|\to|K'|$, but not conversely.
Note that PL maps are maps between polyhedra (carriers), while simplicial maps also depend on the chosen triangulations.

\subsection{Face posets and the upper Alexandrov topology}\label{subsec:faceposets}

To any poset we can assign a topology compatible with the topological and polyhedral semantics.
\begin{definition}
Let $(P,\leq)$ be a poset, $x\in P$.
We call \[{\uparrow} x:=\set{p\in P: x\leq p}\]
and dually
\[{\downarrow} x:=\set{p\in P: p\leq x}\]
A subset $U\subseteq P$ is an \textbf{up-set} if $x\in U$ implies ${\uparrow} x\subseteq U$,
and a \textbf{down-set} if $x\in U$ implies ${\downarrow} x\subseteq U$.
\end{definition}
\begin{definition}[Upper Alexandrov topology]
    Let $(P,\leq)$ be a poset.
    We call the \textbf{upper Alexandrov} topology (or \textbf{up-set topology}) on $P$ the collection of up-sets, i.e.
    \[U\in\tau \text{ if and only if }U \text{ is an up-set}.\]
\end{definition}
Recall that being Alexandrov is a property of a topology: a topology is \textbf{Alexandrov} if arbitrary intersections of opens are open.
{The up-set topology is Alexandrov, and so is the topology of down-sets; the adjective ``upper'' distinguishes the two.
Unless otherwise stated, a poset is always equipped with the upper Alexandrov topology.}
In this topology the closure of a subset is its downward closure,
so the topological semantics on a poset coincides with its Kripke semantics.

\begin{definition}[Kripke frame]
    A (binary, \textbf{Kripke) frame} is a pair $(W,R)$ where $W$ is a non-empty set and $R\subseteq W\times W$ is a binary relation.
    The frame is \textbf{transitive} if $R$ is transitive, and \textbf{finite} if $W$ is finite.
    In particular, every poset $(W,\leq)$ is a reflexive, transitive and antisymmetric frame.
\end{definition}
Recall that, given (binary) Kripke frames $(W,R)$ and $(W',R')$,
a function $f:W\to W'$ is called a \textbf{p-morphism} if and only if it satisfies the conditions
\begin{enumerate}
    \item $w R w'$ implies $f(w) R f(w')$;
    \item $f(v) R w'$ implies that there exists $w\in W$ such that $v R w$ and $f(w)=w'$.
\end{enumerate}
More generally, reflexive and transitive frames (quasi-ordered sets)
are in one-to-one correspondence with Alexandrov spaces;
this is an isomorphism of categories, under which continuous maps
correspond to monotone maps and open continuous maps correspond to p-morphisms.

If $R=\leq$ is a partial order, \rev{the two conditions of being a p-morphism} become equivalent to
\[\forall w\in W.\ {\uparrow} f(w)=f({\uparrow} w).\]

We will also need (posetal) up-reductions:
\begin{definition}[posetal up-reduction]\label{posetal}
    Let $P,Q$ be posets, we call a \textbf{posetal up-reduction} $f:P\upred Q$ a surjective partial map
    defined on an up-set $U$ of $P$ such that $\restr{f}{U}$ is a p-morphism.
\end{definition}

\begin{definition}[Face poset]
    Let $K=(V,\Sigma)$ be a simplicial complex.
    We call $[K]=(\Sigma,\subseteq)$ the \textbf{face poset} of $K$.
\end{definition}

{The face poset $[K]$ determines the polyhedron $|K|$ up to PL-homeomorphism:}
\begin{lemma}
    Let $K,K'$ be two simplicial complexes with $[K]\simeq [K']$ (isomorphic as posets).
    Then there exists a PL-homeomorphism $|K|\to |K'|$.
\end{lemma}
\begin{proof}
    See \cite[Lemma 2.18]{PLTopology}.
\end{proof}

\rev{The relative interiors of the faces of $K$ partition $|K|$.
This gives the following map.}

\begin{definition}[Carrier map]\label{carrier}
    Let $K=(V,\Sigma)$ be a simplicial complex.
    For $x\in|K|$ we call the unique face $\sigma_x\in\Sigma$ such that $x\in\RelInt(\sigma_x)$ the \textbf{carrier} of $x$,
    and we call
    \[c_K:|K|\to[K],\qquad x\mapsto\sigma_x\]
    the \textbf{carrier map} of $K$.
\end{definition}
{\revcolor
For every $\sigma\in[K]$ we have
$c_K^{\gets}(\{\sigma\})=\RelInt(\sigma)$.
In particular, $c_K$ is surjective. For $U\subseteq[K]$ we call
\[
    |U|:=c_K^{\gets}(U)
    =\bigsqcup_{\sigma\in U}\RelInt(\sigma)
\]
the \textbf{realization} of $U$.
The assignment $\sigma\mapsto\RelInt(\sigma)$ identifies $[K]$
with the poset of relative interiors of faces of $K$ ordered by
\[
    \RelInt(\tau)\leq\RelInt(\sigma)
    \quad\Longleftrightarrow\quad
    \RelInt(\tau)\subseteq\Cl(\RelInt(\sigma)).
\]

\begin{proposition}[Realization]\label{realization}
    Let $K$ be a simplicial complex. The realization map
    \[
        |{-}|=c_K^{\gets}\colon
        \bigl(\Pp([K]),{\downarrow}\bigr)
        \hookrightarrow
        \bigl(\Pp(|K|),\Cl\bigr)
    \]
    is an embedding of closure algebras. In other words, it is an
    injective Boolean algebra homomorphism satisfying
    $\Cl(|U|)=|{\downarrow}U|$ for every $U\subseteq[K]$, where
    ${\downarrow}U=\bigcup_{\sigma\in U}{\downarrow}\sigma$
    and closure is taken in $|K|$.
\end{proposition}
\begin{proof}
    Since $c_K$ is surjective, its inverse image map is an injective
    Boolean algebra homomorphism. As $U$ is finite, we have
    \[
        \Cl(|U|)
        =\bigcup_{\sigma\in U}\Cl(\RelInt(\sigma))
        =\bigcup_{\sigma\in U}\sigma
        =|{\downarrow}U|.
    \]
    The last equality holds because each simplex is the disjoint union
    of the relative interiors of all its faces.
\end{proof}

\begin{lemma}[Up-sets are open]\label{upsetsopen}
    Let $K$ be a simplicial complex and $U\subseteq[K]$.
    Then $|U|$ is open in $|K|$ if and only if $U$ is an up-set.
    Dually, $|U|$ is closed in $|K|$ if and only if $U$ is a down-set.
\end{lemma}
\begin{proof}
    By Proposition~\ref{realization},
    \[
        |U|\text{ is closed}
        \iff |U|=|{\downarrow}U|
        \iff U={\downarrow}U.
    \]
    The assertion about open sets follows by taking complements,
    since $|K|\setminus|U|=|[K]\setminus U|$.
\end{proof}

We next consider how p-morphisms between face posets behave under
subdivision. The following two lemmas are due to Dekker.
}

\begin{lemma}[Subdivision maps, {\cite[2.78]{Dekker}}]\label{subpm}
    \rev{Let $L$ be a subdivision of a simplicial complex $K$.
    The \textbf{subdivision map} $\pi\colon[L]\to[K]$ sends each
    face $\tau$ of $L$ to the unique face $\pi(\tau)$ of $K$ such that
    $\RelInt(\tau)\subseteq\RelInt(\pi(\tau))$.
    This map is a surjective p-morphism.}
\end{lemma}
\rev{In particular, $c_K=\pi\circ c_L$. Thus for $U\subseteq[K]$
we have $c_K^{\gets}(U)=c_L^{\gets}(\pi^{\gets}(U))$, so every set
realized in $K$ is also realized in $L$.}

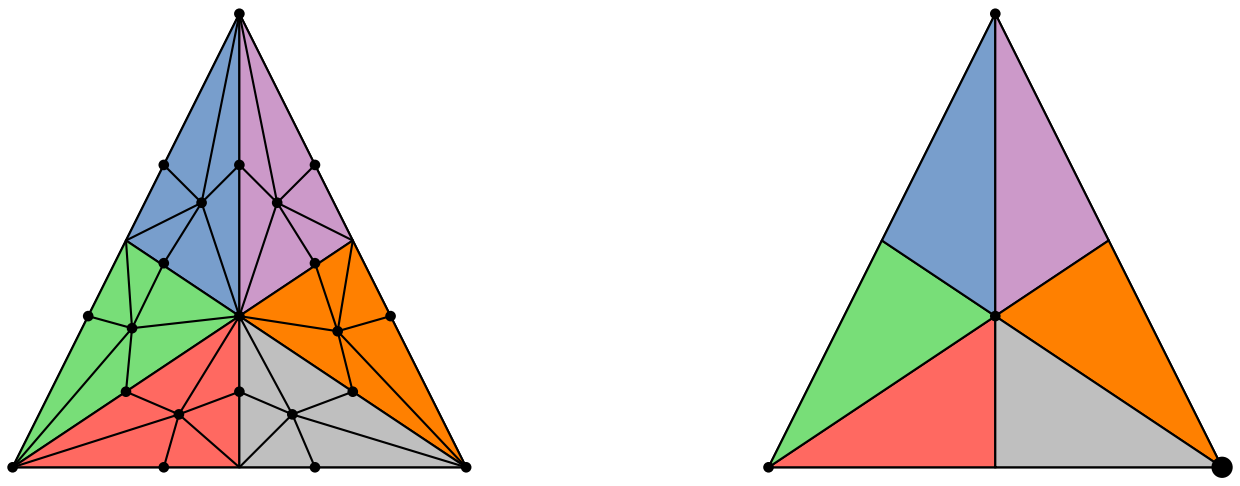
\begin{figure}[H]
    \begin{tikzpicture}[scale=1]
  \coordinate (A) at (0.00, 0.00);
  \coordinate (B) at (3.00, 0.00);
  \coordinate (C) at (1.50, 3.00);
  \coordinate (D) at (1.50, 1.00);
  \coordinate (E) at (1.50, 0.00);
  \coordinate (F) at (0.75, 1.50);
  \coordinate (G) at (2.25, 1.50);
  \coordinate (H) at (-2.00, 0.00);
  \coordinate (I) at (-5.00, 0.00);
  \coordinate (J) at (-3.50, 3.00);
  \coordinate (K) at (-2.75, 1.50);
  \coordinate (L) at (-4.25, 1.50);
  \coordinate (M) at (-3.50, 0.00);
  \coordinate (N) at (-3.50, 1.00);
  \coordinate (O) at (-3.75, 1.75);
  \coordinate (P) at (-3.25, 1.75);
  \coordinate (Q) at (-4.21, 0.92);
  \coordinate (R) at (-3.90, 0.35);
  \coordinate (S) at (-3.15, 0.35);
  \coordinate (T) at (-2.85, 0.90);
  \coordinate (U) at (-4.00, 2.00);
  \coordinate (V) at (-3.00, 2.00);
  \coordinate (W) at (-4.50, 1.00);
  \coordinate (X) at (-3.50, 0.50);
  \coordinate (Y) at (-4.00, 0.00);
  \coordinate (Z) at (-3.00, 0.00);
  \coordinate (AA) at (-2.50, 1.00);
  \coordinate (AB) at (-4.25, 0.50);
  \coordinate (AC) at (-2.75, 0.50);
  \coordinate (AD) at (-4.00, 1.35);
  \coordinate (AE) at (-3.00, 1.35);
  \coordinate (AF) at (-3.50, 2.00);

  \draw (A) -- (C) -- (B) -- cycle;
  \filldraw[fill=pastelred] (A) -- (D) -- (E) -- cycle;
  \filldraw[fill=pastelgreen] (A) -- (D) -- (F) -- cycle;
  \filldraw[fill=pastelblue] (F) -- (D) -- (C) -- cycle;
  \filldraw[fill=pastelviolet] (D) -- (C) -- (G) -- cycle;
  \filldraw[fill=orange] (D) -- (B) -- (G) -- cycle;
  \filldraw[fill=lightgray] (E) -- (D) -- (B) -- cycle;
  \draw (H) -- (I) -- (J) -- cycle;
  \draw (I) -- (K);
  \draw (H) -- (L);
  \draw (J) -- (M);
  \filldraw[fill=pastelblue] (L) -- (J) -- (N) -- cycle;
  \filldraw[fill=pastelviolet] (N) -- (J) -- (K) -- cycle;
  \filldraw[fill=pastelgreen] (L) -- (I) -- (N) -- cycle;
  \filldraw[fill=pastelred] (I) -- (N) -- (M) -- cycle;
  \filldraw[fill=orange] (H) -- (K) -- (N) -- cycle;
  \draw (AD) -- (O);
  \draw (O) -- (N);
  \draw (O) -- (AF);
  \draw (O) -- (J);
  \draw (O) -- (U);
  \draw (O) -- (L);
  \filldraw[fill=lightgray] (M) -- (N) -- (H) -- cycle;
  \draw (J) -- (P);
  \draw (P) -- (AF);
  \draw (P) -- (V);
  \draw (P) -- (K);
  \draw (P) -- (AE);
  \draw (P) -- (N);
  \draw (L) -- (Q);
  \draw (Q) -- (W);
  \draw (Q) -- (N);
  \draw (Q) -- (AD);
  \draw (Q) -- (AB);
  \draw (Q) -- (I);
  \draw (AB) -- (R);
  \draw (R) -- (N);
  \draw (R) -- (X);
  \draw (R) -- (M);
  \draw (R) -- (Y);
  \draw (R) -- (I);
  \draw (N) -- (S);
  \draw (X) -- (S);
  \draw (S) -- (AC);
  \draw (S) -- (M);
  \draw (S) -- (Z);
  \draw (S) -- (H);
  \draw (N) -- (T);
  \draw (T) -- (AE);
  \draw (T) -- (K);
  \draw (T) -- (AA);
  \draw (T) -- (AC);
  \draw (T) -- (H);
  \fill[black] (A) circle (1pt);
  \fill[black] (B) circle (2pt);
  \fill[black] (C) circle (1pt);
  \fill[black] (D) circle (1pt);
  \fill[black] (H) circle (1pt);
  \fill[black] (I) circle (1pt);
  \fill[black] (J) circle (1pt);
  \fill[black] (N) circle (1pt);
  \fill[black] (O) circle (1pt);
  \fill[black] (P) circle (1pt);
  \fill[black] (Q) circle (1pt);
  \fill[black] (R) circle (1pt);
  \fill[black] (S) circle (1pt);
  \fill[black] (T) circle (1pt);
  \fill[black] (U) circle (1pt);
  \fill[black] (V) circle (1pt);
  \fill[black] (W) circle (1pt);
  \fill[black] (X) circle (1pt);
  \fill[black] (Y) circle (1pt);
  \fill[black] (Z) circle (1pt);
  \fill[black] (AA) circle (1pt);
  \fill[black] (AB) circle (1pt);
  \fill[black] (AC) circle (1pt);
  \fill[black] (AD) circle (1pt);
  \fill[black] (AE) circle (1pt);
  \fill[black] (AF) circle (1pt);
\end{tikzpicture}
\caption{The subdivision map of Lemma \ref{subpm} for a subdivision $L$ (left) of a triangulation $K$ of the $2$-simplex (right): each maximal simplex of $L$ is mapped to the maximal simplex of $K$ of the same colour.}
\end{figure}

\begin{lemma}[Subdividing p-morphisms, {\cite[Theorem~4.1]{Dekker}}]\label{extension}
    Let $K,K'$ be simplicial complexes, $D\subseteq[K]$ an up-set and $f:[K]\rightharpoonup[K']$ a partial map
    with domain $D$ whose restriction $\restr{f}{D}$ is a p-morphism (not necessarily surjective).
    Let $L'$ be a subdivision of $K'$, with subdivision map $\pi':[L']\to[K']$ (Lemma \ref{subpm}).
    Then there exist a subdivision $L$ of $K$, with subdivision map $\pi:[L]\to[K]$, and a partial map $g:[L]\rightharpoonup[L']$ with domain the up-set $\pi^{\gets}(D)$,
    whose restriction to it is a p-morphism, such that the following square commutes on $\pi^{\gets}(D)$:
    \[\begin{tikzcd}[ampersand replacement=\&]
	{[K]} \& {[K']} \\
	{[L]} \& {[L']}
	\arrow["f", from=1-1, to=1-2, harpoon]
	\arrow["\pi", from=2-1, to=1-1]
	\arrow["g"', from=2-1, to=2-2, harpoon]
	\arrow["{\pi'}"', from=2-2, to=1-2]
    \end{tikzcd}\]
\end{lemma}
Dekker works with complexes containing the empty simplex as a root; since $f$ never takes the value $\emptyset$ and $\pi'^{\gets}(\emptyset)=\set{\emptyset}$,
the commutativity of the square forces $g$ to avoid $\emptyset$ as well, so the statement transfers to face posets.

Informally, Dekker's construction goes as follows.
It suffices to treat the starring of $K'$ at a single point $w\in\RelInt(\delta)$, for some $\delta\in[K']$;
these are exactly the subdivisions of $K'$ with a single new vertex.
Not every subdivision is a composite of starrings, but every subdivision is refined by one, which is enough (see the proof of Proposition \ref{extensionsurj}).
Then $L$ and $g$ are built one face of $K$ at a time, starting from the lowest dimensions.
When a face $\sigma$ with $w\in f(\sigma)$ is reached, $\sigma$ is subdivided, and each new face inside it is sent to a face of $L'$
obtained from $f(\sigma)$ by always keeping $w$ and the vertices of $f(\sigma)$ outside $\delta$,
but keeping only some of the vertices of $\delta$, chosen by an auxiliary map $\overline{f}$ \cite[Lemma 4.14]{Dekker}.

\begin{proposition}\label{extensionsurj}
    In Lemma \ref{extension}, if $f$ is moreover surjective (i.e.\ a posetal up-reduction), then $g$ can be chosen surjective;
    so $g:[L]\upred[L']$ is a posetal up-reduction with domain $\pi^{\gets}(D)$.
\end{proposition}
\begin{proof}
    Surjectivity is not part of the statement of \cite[Theorem 4.1]{Dekker}, but it follows from its proof.
    As there, we may assume that $L'$ is the starring of $K'$ at a single point $w\in\RelInt(\delta)$, for some $\delta\in[K']$ with $\dim\delta\geq 1$.
    Indeed, not every subdivision is a composite of starrings
    (e.g.\ subdivide a triangle $abc$ by a slightly rotated inner triangle $pqr$ and the triangles $abp,bcq,car,bqp,crq,apr$:
    each of $p,q,r$ has degree $4$ and lies on neither diagonal of its link, so none of them can have been starred last),
    but some iterated starring $S$ of $K'$ refines $L'$ \cite[Lemma 4, p.~8]{Zeeman} (see also \rev{\cite[Lemma~3.5 in the arXiv version]{AdiprasitoPak}}).
    Lifting $f$ one starring at a time, using at each step the case treated below,
    yields a subdivision $L$ of $K$ and a surjective $h:[L]\upred[S]$ with domain $\pi^{\gets}(D)$.
    Then $g:=\rho\circ h$, where $\rho:[S]\to[L']$ is the subdivision map, is a surjective p-morphism (Lemma \ref{subpm}),
    and the square commutes, as subdivision maps compose.

    First note that we only need to show that each vertex $v$ of $L'$ is the image $g(\sigma_v)$ of some $\sigma_v\in\pi^{\gets}(D)$.
    Indeed, $\pi^{\gets}(D)$ is an up-set and $g$ is a p-morphism on it, so
    \[[L']=\bigcup_v{\uparrow} v=\bigcup_v{\uparrow} g(\sigma_v)=\bigcup_v g_\to({\uparrow}\sigma_v)\subseteq g_\to\left(\pi^{\gets}(D)\right).\]

    Let $v$ be a vertex of $K'$. Since $f$ is surjective, there exists $\sigma\in D$ such that $f(\sigma)=v$.
    By the commutativity of the square,
    \[g_\to\left(\pi^{\gets}(\sigma)\right)\subseteq\pi'^{\gets}(v)=\set{v},\]
    and $\pi^{\gets}(\sigma)$ is non-empty (as $\pi$ is surjective) and contained in $\pi^{\gets}(D)$.
    Hence $g(\sigma')=v$ for every $\sigma'\in\pi^{\gets}(\sigma)$.

    Now for $w$, the only new vertex of $L'$.
    Let $\rev{\delta_0:=v_0}<\delta_1<\dots<\delta_k=\delta$ be faces of $\delta$ with $\dim\delta_j=j$, so that $v_0$ is a vertex and $k=\dim\delta$.
    Pick $\sigma_0\in D$ such that $f(\sigma_0)=v_0$; applying $k$ times the second condition in the definition of p-morphism we obtain
    \[\sigma_0<\sigma_1<\dots<\sigma_k \text{ in } D,\qquad f(\sigma_j)=\delta_j,\]
    where the inclusions are strict because the images are distinct.
    Then $\sigma:=\sigma_k$ satisfies
    \[f(\sigma)=\delta\qquad\text{and}\qquad\dim\sigma\geq\dim\delta.\]

    Here the commutativity of the square is not enough, since $\pi'^{\gets}(\delta)\neq\set{w}$,
    so we use the construction in the proof of \cite[Theorem 4.1]{Dekker}.
    There $\sigma$, having positive dimension and $w\in f(\sigma)$, is triangulated by \cite[Lemma 4.14]{Dekker}
    with $d=\dim\sigma$ and $d'=\dim\delta$.
    The auxiliary map $\overline{f}$ (see the comment after Lemma \ref{extension}) assigns to each $\tau\in\pi^{\gets}(\sigma)$, i.e.\ each face of $L$ whose relative interior lies in $\RelInt(\sigma)$,
    a proper subset $\overline{f}(\tau)$ of the vertices of $\delta$,
    and $g(\tau)$ is the face of $L'$ whose vertices are
    \[w,\qquad\text{the vertices of }f(\sigma)\text{ not in }\delta,\qquad\text{and the vertices in }\overline{f}(\tau).\]
    \rev{Since $d\geq d'$, the construction at the end of the proof of
    \cite[Lemma~4.14, p.~59]{Dekker} assigns the empty label to the central vertex
    $\tau=\{b(\sigma)\}$, where $b(\sigma)$ is the barycentre of $\sigma$.
    In particular, $\pi(\tau)=\sigma$ and $\overline f(\tau)=\emptyset$.
    As $f(\sigma)=\delta$, the definition of $g$ in \cite[p.~62]{Dekker}
    gives $g(\tau)=w$, identifying a vertex with its singleton face.}
\end{proof}

\rev{Thus, for each prescribed subdivision of the target, we can choose a subdivision
of the source to which the p-morphism lifts. If the original map is surjective,
the lift can be chosen surjective as well.}

\subsection{Modal semantics and triangulations}\label{subsec:semantics}
\rev{We compare the polyhedral semantics of modal logic with the
Kripke semantics on the face posets of triangulations.}

\begin{definition}[Modal language]
    Our language is the standard modal language:
    we assume an infinite set of propositional variables $X$
    and define the formulas $\varphi\in\Ll$ inductively by
    \[\varphi ::= p \mid \bot \mid \lnot\varphi \mid \varphi\vee\psi \mid \d\varphi \qquad (p\in X).\]
\end{definition}
This is a minimal description of our syntax,
where we can assume the ``not'' to be primitive and derive
\begin{itemize}
    \item $\top=\lnot\bot$
    \item $\varphi \wedge \psi=\lnot(\lnot \varphi\vee\lnot\psi)$
    \item $\varphi\to\psi=\lnot \varphi\vee\psi$
    \item $\b \varphi=\lnot\d\lnot\varphi$
\end{itemize}
Our semantics is a tamer version of the topological
semantics for modal logic,
interpreting the box $\b$ as an interior operator
and the diamond $\d$ as a closure operator.

The main difference between polyhedral and topological semantics
is that the evaluations of the elementary propositions are
polyhedral subsets and not arbitrary subsets.

Recall that a polyhedral subset (\ref{Polyhedron}) is a union of relative interiors of subsimplices.

\begin{definition}[Polyhedral semantics]
    Let $P$ be a (compact) polyhedron.
    An \textbf{evaluation} (or valuation) on $P$ is a map $\nu:X\to\Sub(P)$,
    assigning a polyhedral subset to each propositional variable.
    The \textbf{truth set} $\shet{\varphi}_\nu\subseteq P$ of a formula $\varphi$ is defined by induction:
    \begin{itemize}
        \item $\shet{p}_\nu=\nu(p)$ for $p\in X$,
        \item $\shet{\bot}_\nu=\emptyset$,
        \item $\shet{\varphi\vee\psi}_\nu=\shet{\varphi}_\nu\cup\shet{\psi}_\nu$,
        \item $\shet{\lnot\varphi}_\nu=P\setminus \shet{\varphi}_\nu$,
        \item $\shet{\d\varphi}_\nu=\Cl(\shet{\varphi}_\nu)$.
    \end{itemize}
    We say $P,x\models \varphi$ if and only if $x\in \shet{\varphi}_\nu$,
    and we say that $\varphi$ \textbf{is valid in} $P$,
    written $P\models\varphi$, if $P,x\models \varphi$
    for every $x\in P$ and every evaluation $\nu$.
\end{definition}
{\revcolor
\begin{lemma}\label{truthsetspoly}
    For every compact polyhedron $P$, $\Sub(P)$ is a closure subalgebra
    of $(\Pp(P),\Cl)$. In particular, $\shet{\varphi}_\nu\in\Sub(P)$
    for each formula $\varphi$ and each evaluation $\nu$ on $P$.
\end{lemma}
\begin{proof}
    By Proposition~\ref{subBA}, it suffices to show that $\Sub(P)$
    is closed under $\Cl$. Given $U\in\Sub(P)$, choose $K\in\Tr(P)$
    and $A\subseteq[K]$ with $U=|A|$. By Proposition~\ref{realization},
    \[
        \Cl(U)=|{\downarrow}A|\in\Sub(P).
    \]
    The assertion about truth sets follows by induction on $\varphi$.
\end{proof}
}

\begin{definition}
    Let $P$ be a polyhedron.
    We call the \textbf{logic} of $P$ the set
    \[\Log(P):=\set{\varphi\in \Ll:P\models\varphi}.\]
\end{definition}

Recall that the Kripke semantics on a poset $(W,\leq)$ (the relational semantics of S4.Grz on finite posets) interprets the Boolean connectives as usual, together with
\[W,w\models \d\varphi\iff \exists v\geq w: W,v\models\varphi.\]
($\d \varphi$ is true at $w$ if and only if $\varphi$ is true on some element above $w$).
Here a \textbf{valuation} on a poset $W$ is a map $\mu:X\to\Pp(W)$;
its truth sets $\shet{\varphi}_\mu\subseteq W$ are defined as for polyhedra, except that $\shet{\d\varphi}_\mu={\downarrow}\shet{\varphi}_\mu$,
and $W,w\models\varphi$ if and only if $w\in\shet{\varphi}_\mu$.
To keep the two semantics apart, we write $\nu$ for (polyhedral) evaluations on a polyhedron $P$, with values in $\Sub(P)$,
and $\mu$ for valuations on a poset $W$, with values in $\Pp(W)$.
\begin{remark}
As for polyhedra, $\varphi$ is \textbf{valid} in a poset $W$, written $W\models\varphi$,
if $W,w\models\varphi$ for every valuation on $W$ and every $w\in W$,
and the \textbf{logic} of $W$ is $\Log(W):=\set{\varphi\in\Ll:W\models\varphi}$;
in particular, this defines $\Log([K])$ for every simplicial complex $K$.
\end{remark}
\begin{remark}
For a set of formulas $F$ we write $P\models F$ if $P\models\varphi$ for every $\varphi\in F$,
and for a class $\C$ of polyhedra (or of posets) we call
\[\Log(\C):=\bigcap_{P\in\C}\Log(P)\]
the \textbf{logic} of $\C$.
\end{remark}

\rev{To compare the two semantics, we first fix a triangulation.}
\begin{definition}[Compatible evaluation]
    Let $P$ be a compact polyhedron and $K\in\Tr(P)$.
    An evaluation $\nu:X\to\Sub(P)$ is \textbf{compatible} with $K$
    if $\nu(x)$ is a union of relative interiors of faces of $K$ for every propositional variable $x\in X$.
    Its \textbf{induced valuation} on the face poset $[K]$ is the posetal valuation
    \[\nu_K:X\to\Pp([K]),\qquad \nu_K(x):=\set{\sigma\in[K]:\RelInt(\sigma)\subseteq\nu(x)},\]
    so that compatibility means exactly $\nu(x)=c_K^\gets(\nu_K(x))$ for every $x\in X$,
    i.e. that the following diagram commutes:
    \[\begin{tikzcd}[ampersand replacement=\&]
	X \& {\Pp([K])} \\
	\& {\Sub(P)}
	\arrow["{\nu_K}", from=1-1, to=1-2]
	\arrow["\nu"', from=1-1, to=2-2]
	\arrow["{c_K^\gets}", from=1-2, to=2-2]
    \end{tikzcd}\]
\end{definition}
\begin{theorem}[Compatible-valuation truth lemma]\label{truthlemma}
    Let $P$ be a compact polyhedron, $K\in\Tr(P)$ and $\nu$ an evaluation on $P$ compatible with $K$.
    Then for every formula $\varphi$ and every $p\in P$,
    \[P,p\models\varphi\text{ (under $\nu$)}\quad\text{if and only if}\quad[K],c_K(p)\models\varphi\text{ (under $\nu_K$)},\]
    i.e. $\shet{\varphi}_\nu=c_K^\gets(\shet{\varphi}_{\nu_K})$.
\end{theorem}
\begin{proof}
    \rev{By compatibility, $\nu=c_K^{\gets}\circ\nu_K$.
    By Proposition~\ref{realization}, $c_K^{\gets}$ preserves
    the Boolean operations and sends downward closure to topological
    closure. Hence the equality on variables extends by induction
    to every formula $\varphi$ (cf.\ \cite{DBLP,Dekker}).}
\end{proof}
\begin{corollary}\label{logintersection}
    For every compact polyhedron $P$,
    \[\Log(P)=\bigcap_{K\in \Tr(P)}\Log([K]).\]
\end{corollary}
\begin{proof}
    {\revcolor
    ($\subseteq$) Suppose $\varphi\in\Log(P)$ and fix $K\in\Tr(P)$.
    For any valuation $\mu$ on $[K]$, the evaluation
    $\nu:=c_K^{\gets}\circ\mu$ is compatible with $K$ and induces
    $\mu$, since $c_K^{\gets}$ is injective. By Theorem~\ref{truthlemma},
    \[
        c_K^{\gets}(\shet{\varphi}_\mu)
        =\shet{\varphi}_\nu=P=c_K^{\gets}([K]).
    \]
    Thus $\shet{\varphi}_\mu=[K]$, proving $\varphi\in\Log([K])$.

    ($\supseteq$) Suppose $\varphi\notin\Log(P)$. Choose an evaluation
    $\nu$ on $P$ and $p\in P$ with $p\notin\shet{\varphi}_\nu$.
    We may assign $\emptyset$ to every variable absent from $\varphi$
    without changing its truth set. Since only finitely many variables
    occur in $\varphi$, Lemma~\ref{simtriang} gives a triangulation
    $K$ of $P$ compatible with $\nu$. By Theorem~\ref{truthlemma},
    $c_K(p)\notin\shet{\varphi}_{\nu_K}$, so $\varphi\notin\Log([K])$.}
\end{proof}

\rev{Equivalently, a formula is valid on $P$ if and only if it is valid
on the face poset of every triangulation of $P$. By negation, a formula
is satisfiable on $P$ if and only if it is satisfiable on the face
poset of some triangulation of $P$.}

{\revcolor
\begin{remark}[Connection with Heyting algebras]
Let $K$ be a triangulation of $P$. By Proposition~\ref{realization},
the image $\mathcal A_K:=\{\,|U|:U\subseteq[K]\,\}$ of the realization
map is a finite closure subalgebra of $\Sub(P)$. By
Lemma~\ref{upsetsopen}, restricting realization to open elements gives
the Heyting algebra isomorphism
\[
    \operatorname{Up}([K])\longrightarrow
    \{A\in\mathcal A_K:A\text{ is open in }P\},
    \qquad U\longmapsto |U|,
\]
of \cite[Lemma~4.3]{BezhanishviliMarraMcNeillPedrini2018}.
Here $\operatorname{Up}([K])$ denotes the Heyting algebra of up-sets
of $[K]$.

If $L$ subdivides $K$, then $\mathcal A_K\subseteq\mathcal A_L$
by the observation following Lemma~\ref{subpm}. Since any two
triangulations of $P$ have a common subdivision,
\[
    \Sub(P)=\bigcup_{K\in\Tr(P)}\mathcal A_K
\]
is a directed union of finite closure algebras and hence is locally
finite. This also explains Corollary~\ref{logintersection}, since
each formula involves only finitely many variables.
For the corresponding results in intuitionistic logic, see
\cite[\S3]{BezhanishviliMarraMcNeillPedrini2018},
\cite[Lemma~3.5 and Theorem~3.6]{AdamDayEtAl2023}
and \cite[\S3.2]{AdamDayEtAl2021}.

In fact, each $\RelInt(\sigma)$ is the difference of two closed
polyhedral subsets, namely $\sigma$ and the union of its proper
faces. Thus the open polyhedral subsets of $P$ generate $\Sub(P)$
as a Boolean algebra. In the terminology of Esakia
\cite[Definition~2.5.6]{Esakia2019}, $\Sub(P)$ is therefore
a \emph{skeletal closure algebra}, whose skeleton is precisely
the Heyting algebra of open polyhedral subsets of $P$.
Consequently, by the McKinsey--Tarski theorem
\cite[\S1, Theorems~1.15, 1.17 and~1.18]{McKinseyTarski1946}
(see also \cite[\S2.5]{Esakia2019}),
$\Sub(P)$ is isomorphic to the free Boolean extension
of the Heyting algebra of open polyhedral subsets of $P$.
\end{remark}
}

\begin{definition}
    The \textbf{Grzegorczyk formula} is
    \[\mathrm{Grz}:=\b(\b(\varphi\to\b\varphi)\to\varphi)\to \varphi.\]
\end{definition}
\begin{remark}
\rev{$S4.\text{Grz}$, the extension of $S4$ by Grz, is the logic
of finite posets (see \cite{ChagrovZakharyaschev1997}).
In fact, it is also precisely the logic of all compact polyhedra
(see \cite[Theorem~4.6]{BezhanishviliEtAl2024}).

Indeed, since every face poset $[K]$ is finite,
Corollary~\ref{logintersection} gives
$S4.\text{Grz}\subseteq\Log(P)$ for every compact polyhedron $P$.
Conversely, by
\cite[Theorem~5.1]{BezhanishviliMarraMcNeillPedrini2018},
every finite poset $F$ is a surjective p-morphic image
of the face poset $[K]$ of some simplicial complex $K$.
Hence
\[
    \Log(|K|)\subseteq\Log([K])\subseteq\Log(F).
\]
Taking the intersection over all finite posets yields
the reverse inclusion.}
\end{remark}
\subsection{Definability and characteristic formulas}\label{subsec:definability}
Validity is a relation between compact polyhedra and formulas,
so it induces a Galois connection between classes of polyhedra and sets of formulas,
given by $\Log(\cdot)$ and by $\Pol(\cdot)$ below.
Its fixed points are the polyhedrally complete logics on one side
and the modally definable classes on the other.
Polyhedral completeness has been investigated before (see e.g.\ \cite{BezhanishviliMarraMcNeillPedrini2018,AdamDayEtAl2021,Dekker});
here we address modal definability.
Given a set of formulas $F$, we consider the class of polyhedra validating it:

\begin{definition}
    \label{MD1}
    Let $\Gamma\subseteq \Ll$ be a set of formulas.
    We call $\Pol(\Gamma)$ the class of (compact) polyhedra validating every formula of $\Gamma$, i.e.
    \[\Pol(\Gamma)=\set{P\in\Plhdr: \forall\varphi\in \Gamma.
    P\models\varphi}\]
    where $\Plhdr$ denotes the class of all compact polyhedra (following \cite{Dekker}).
\end{definition}
\begin{definition}[Modally definable class]\label{MD2}
    A class $\C\subseteq\Plhdr$ is \textbf{modally definable} if $\C=\Pol(\Gamma)$ for some set of formulas $\Gamma$.
\end{definition}

\begin{lemma}\label{logpol}
    Let $\C\subseteq\Plhdr$. Then $\C\subseteq\Pol(\Log(\C))$,
    and $\C$ is modally definable if and only if $\C=\Pol(\Log(\C))$.
\end{lemma}
\begin{proof}
    Every $P\in\C$ validates $\Log(\C)$, so $\C\subseteq\Pol(\Log(\C))$.
    If $\C=\Pol(\Gamma)$, then every $P\in\C$ validates $\Gamma$, so $\Gamma\subseteq\Log(\C)$ and hence $\Pol(\Log(\C))\subseteq\Pol(\Gamma)=\C$.
    The converse holds by taking $\Gamma=\Log(\C)$.
\end{proof}

\rev{For frame classes closed under ultrapowers, the classical Goldblatt--Thomason theorem
combines three closure conditions with reflection of ultrafilter extensions
\cite[Theorem~5.54]{Blackburn_Rijke_Venema_2001}. We recall the finite transitive version
that motivates our characterization.}

\begin{definition}[Generated subframe]
    \rev{Let $(W,R)$ be a frame. A nonempty subset $V\subseteq W$ induces a
    \textbf{generated subframe} if $v\in V$ and $vRv'$ imply $v'\in V$.
    We identify this subframe with $V$ equipped with the restricted relation.
    For a poset this is precisely a nonempty up-set.}
\end{definition}

\begin{theorem}[Goldblatt-Thomason for finite transitive frames (I)]
    \label{GTFT1}
    A class of finite transitive frames $\C$ is modally definable \rev{(relative to the class of all finite transitive frames)} if and only if it is closed under
    \begin{enumerate}
        \item finite disjoint unions,
        \item generated subframes,
        \item p-morphic images.
    \end{enumerate}
\end{theorem}
\begin{proof}
    See \rev{\cite[Theorem~3.21]{Blackburn_Rijke_Venema_2001}.}
\end{proof}

\rev{An \textbf{up-reduction} from a transitive frame $X$ to a transitive frame $Y$
is a partial map on $X$ whose domain is a nonempty generated subframe and whose restriction
to this domain is a surjective p-morphism onto $Y$. For posets this agrees with Definition~\ref{posetal}.}
\begin{corollary}[Goldblatt-Thomason for finite transitive frames (II)]
    A class of finite transitive frames $\C$ is modally definable \rev{(relative to the class of all finite transitive frames)} if and only if it is closed under
    \begin{enumerate}
        \item finite disjoint unions,
        \item[(3')] \rev{up-reductions.}
    \end{enumerate}
\end{corollary}
\begin{proof}
    Suppose $\C$ is closed under the conditions (1),(2), and (3) of \ref{GTFT1}.
    Let $X\in \C$ and let $f:X\upred Y$ be an up-reduction.
    As an up-reduction is a partial function, call $U$
    the domain of definition of $f$.
    Thanks to condition (2) we know that $U\in \C$.

    Then $\restr{f}{U}: U\twoheadrightarrow Y$ is a surjective p-morphism,
    so $Y$ is a p-morphic image of $U$, and thus by (3) $Y\in \C$.
    This means that $\C$ is closed under (3').

    Conversely, suppose that $\C$ is closed under (1) and (3').
    Let $X\in \C$ and let $U$ be a generated subframe of
    $X$.
    Then the identity on $U$,
    seen as a partial map $X\to U$, is an up-reduction.
    Similarly, if $Y$ is a p-morphic image of $X$, then,
    since $X$ is a generated subframe of $X$, we may extract an up-reduction $X\upred Y$.
\end{proof}

\rev{For a finite rooted poset we can express the absence of an up-reduction onto it
by the validity of a single modal formula. Such characteristic formulas are called \emph{Jankov-Fine} formulas. We will not be concerned with their explicit syntactic shape here, however we will rely on the following:}

\begin{theorem}[Jankov-Fine]\label{JF}
    Let $U$ be a finite rooted poset.
    Then there exists a formula $\chi(U)$ such that, for every finite poset $F$,
    \[F\not\models\chi(U)\quad\text{if and only if}\quad\text{there is a posetal up-reduction }F\upred U.\]
    In particular $U\not\models\chi(U)$.
\end{theorem}
\begin{proof}
    See \cite[Sec.~3.4]{Blackburn_Rijke_Venema_2001} \rev{(with the caveat that their version of the characteristic formula of $U$ is the negation of our $\chi(U)$)},
    or \cite[Def.~2.73]{Dekker}.
\end{proof}
\begin{corollary}\label{JFclass}
    Let $\C$ be a class of finite posets closed under finite disjoint unions and posetal up-reductions.
    Then a finite poset $F$ belongs to $\C$ if and only if $F\models\chi(U)$ for every finite rooted poset $U\notin\C$.
\end{corollary}
\begin{proof}
    If $F\in\C$ and $F\not\models\chi(U)$, then $F\upred U$ by Theorem \ref{JF}, so $U\in\C$.
    Conversely, let $F\notin\C$. Since $F$ is a p-morphic image of $\bigsqcup_{w\in F}{\uparrow} w$,
    some rooted ${\uparrow} w$ is not in $\C$; as ${\uparrow} w$ is an up-set of $F$, the identity on it is a posetal up-reduction $F\upred{\uparrow} w$,
    so $F\not\models\chi({\uparrow} w)$ by Theorem \ref{JF}.
\end{proof}

%% file: Sections/2.tex
\section{Face up-reductions}\label{sec:fupred}
\rev{Generated subframes of a face poset correspond to nonempty open polyhedral subsets
realized in that triangulation. Such a subset need not be compact. We therefore combine
restriction to an open domain with a surjection onto the target. We first take the target
to be a polyhedron and then consider maps into its face posets.}

\subsection{Polyhedral up-reductions}
The topological Goldblatt-Thomason theorem \cite{TENCATE} states that an $L_t$-definable class of topological spaces
(or, more generally, one closed under ultrapowers) is modally definable if and only if
it is closed under topological sums, open subspaces and images of open continuous maps,
and reflects Alexandroff extensions.

Recall that taking open subspaces and taking images under open continuous maps are well-known validity-preserving operations on topological spaces \cite{Gabelaia2001ModalDI}.
Open subspaces of compact polyhedra, however, are in general not compact, as discussed above,
so we combine the two operations, as for up-reductions of Kripke frames.

\begin{definition}[Polyhedral up-reduction]\label{polyupred}
    Let $P,Q$ be polyhedra.
    We call a \textbf{polyhedral up-reduction} any surjective partial map
    $f:P\upred Q$ such that
    \begin{itemize}
        \item the domain of $f$ is an open polyhedral subset $U$ of $P$,
        \item $f$ is a polyhedral map, i.e. the preimage of every polyhedral subset of $Q$ is a polyhedral subset of $P$,
        \item $\restr{f}{U}$ is open and continuous.
    \end{itemize}
\end{definition}

Note that these maps are in general not simplicial maps in the sense of Section \ref{subsec:polyhedra},
nor even PL maps: every PL map is polyhedral, but the converse fails even for homeomorphisms,
e.g.\ $x\mapsto x^2$ on $[0,1]$. This is why we call them polyhedral.

We showed, moreover, that every open subset of the face poset of a polyhedron (in the upper Alexandrov topology) corresponds
to an open polyhedral subset.

\[\begin{tikzcd}[ampersand replacement=\&]
	{\text{Open Subset}} \&\& {\text{Open Polyhedral Subset}} \&\& {\text{Upper Alexandrov open}}
	\arrow["{/}"{marking, allow upside down}, shift right=2, Rightarrow, from=1-1, to=1-3]
	\arrow[shift right=2, Rightarrow, from=1-3, to=1-1]
	\arrow["{\exists \text{ subdivision}}"', shift right=2, Rightarrow, dashed, from=1-3, to=1-5]
	\arrow["{\text{realizes to}}"', shift right=2, Rightarrow, from=1-5, to=1-3]
\end{tikzcd}\]

\subsection{Face up-reductions}
We use this correspondence to define a weaker version of the up-reduction between polyhedra,
not asking \rev{for} an open polyhedral map \rev{onto a target} polyhedron \rev{itself} but only to its face poset with the upper Alexandrov topology.

\begin{definition}[Face up-reduction]\label{fupreddef}
    Let $P,Q$ be compact polyhedra.
    We say that $P$ \textbf{face up-reduces} to $Q$, in symbols $P\fupred Q$, if there exist
    a (finite) triangulation $K$ of $Q$,
    an open polyhedral subset $U\subseteq P$, and an open continuous surjection
    $f:U\to[K]$ such that $f^{\gets}(w)\in\Sub(P)$ for each $w\in[K]$.

    In such a case $f$ is called a \textbf{face up-reduction} of $P$ onto $Q$, also written $f:P\fupred Q$,
    and we say that $P$ face up-reduces to $Q$ \textbf{via} $K$,
    or that $K$ \textbf{realizes} the face up-reduction.
\end{definition}
Since $[K]$ is finite and $\Sub(P)$ is a Boolean algebra (Proposition \ref{subBA}),
the preimage $f^\gets(W)=\bigcup_{w\in W}f^\gets(w)$
of any subset $W\subseteq[K]$ is a polyhedral subset of $P$; in particular,
the preimage of every open of $[K]$ is an open polyhedral subset of $P$.
We will show in Lemma \ref{anytriang} that the choice of $K$ is not essential.

We note the following:
\begin{proposition}\label{carrierfupred}
    Let $Q$ be a compact polyhedron and $K\in\Tr(Q)$.
    Then the carrier map $c_K:Q\to[K]$ is a face up-reduction of $Q$ onto itself via $K$.
    In particular, $Q\fupred Q$ via any triangulation of $Q$.
\end{proposition}
\begin{proof}
    We check the conditions of Definition \ref{fupreddef}, with domain the whole of $Q$,
    which is trivially an open polyhedral subset of $Q$.
    \begin{itemize}
        \item \emph{Surjective:} every face $\sigma$ of $K$ has non-empty relative interior, and $c_K(x)=\sigma$ for every $x\in\RelInt(\sigma)$.
        \item \emph{Polyhedral fibers:} $c_K^\gets(\sigma)=\RelInt(\sigma)$, which is a polyhedral subset of $Q$ (Definition \ref{Polyhedron}).
        \item \emph{Continuous:} the opens of $[K]$ are its up-sets, and for an up-set $W\subseteq[K]$
        the preimage $c_K^\gets(W)=|W|$ is open by Lemma \ref{upsetsopen}.
        \item \emph{Open:} let $O\subseteq Q$ be open; we show that $c_K(O)$ is an up-set.
        Let $\sigma\in c_K(O)$, say $\sigma=c_K(x)$ with $x\in O$, and let $\tau\supseteq\sigma$.
        Then $x\in\sigma\subseteq\tau=\Cl(\RelInt(\tau))$, so the open neighbourhood $O$ of $x$ meets $\RelInt(\tau)$,
        say at $y$; hence $\tau=c_K(y)\in c_K(O)$.
    \end{itemize}
\end{proof}
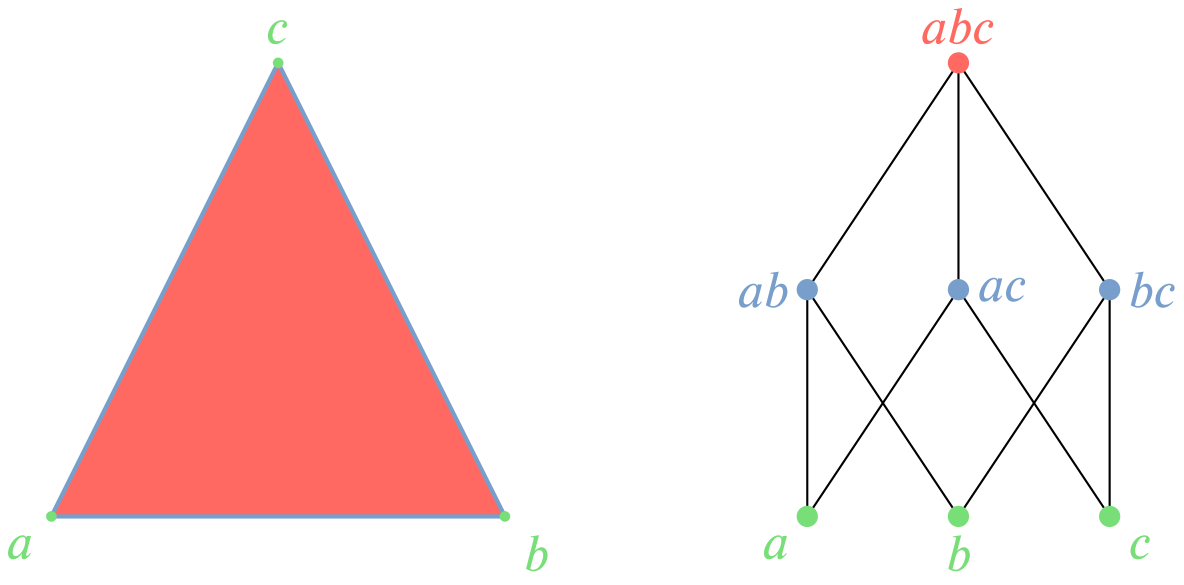
\begin{figure}[H]
\centering
\begin{tikzpicture}[scale=1]
  \coordinate (A) at (0.00, 0.00);
  \coordinate (B) at (3.00, 0.00);
  \coordinate (C) at (1.50, 3.00);
  \coordinate (D) at (5.00, 0.00);
  \coordinate (E) at (6.00, 0.00);
  \coordinate (F) at (7.00, 0.00);
  \coordinate (G) at (5.00, 1.50);
  \coordinate (H) at (6.00, 1.50);
  \coordinate (I) at (7.00, 1.50);
  \coordinate (J) at (6.00, 3.00);

  \filldraw[thick, pastelblue, fill=pastelred] (A) -- (B) -- (C) -- cycle;
  \draw (J) -- (H);
  \draw (G) -- (J);
  \draw (E) -- (I);
  \draw (G) -- (E);
  \draw (J) -- (I);
  \draw (D) -- (G);
  \draw (D) -- (H);
  \draw (H) -- (F);
  \draw (F) -- (I);
  \fill[pastelgreen] (A) circle (1pt);
  \node[below left, pastelgreen] at (A) {$a$};
  \fill[pastelgreen] (B) circle (1pt);
  \node[below right, pastelgreen] at (B) {$b$};
  \fill[pastelgreen] (C) circle (1pt);
  \node[above, pastelgreen] at (C) {$c$};
  \fill[pastelgreen] (D) circle (2pt);
  \node[below left, pastelgreen] at (D) {$a$};
  \fill[pastelgreen] (E) circle (2pt);
  \node[below, pastelgreen] at (E) {$b$};
  \fill[pastelgreen] (F) circle (2pt);
  \node[below right, pastelgreen] at (F) {$c$};
  \fill[pastelblue] (G) circle (2pt);
  \node[left, pastelblue] at (G) {$ab$};
  \fill[pastelblue] (H) circle (2pt);
  \node[right, pastelblue] at (H) {$ac$};
  \fill[pastelblue] (I) circle (2pt);
  \node[right, pastelblue] at (I) {$bc$};
  \fill[pastelred] (J) circle (2pt);
  \node[above, pastelred] at (J) {$abc$};
\end{tikzpicture}
\caption{a face up-reduction of $\Delta_2$ to itself, every point on the left is mapped to the appropriate element of the poset of the same colour and label}
\end{figure}
\begin{corollary}\label{fupred}
    If there exists a polyhedral up-reduction $P\upred Q$, then $P\fupred Q$.
\end{corollary}
\begin{proof}
    Let $f:P\upred Q$ be a polyhedral up-reduction with domain $U$,
    and let $L$ be any triangulation of $Q$.
    Then $c_L\circ \restr{f}{U}:U\to[L]$ is an open continuous surjection, as a composite of two such maps,
    and its fibers $f^\gets(\RelInt(\sigma))$ are polyhedral subsets of $P$, since $f$ is a polyhedral map.
\end{proof}

Face up-reductions factor through morphisms of posets: if $P$ face up-reduces to $Q$ via a triangulation $L$,
then the face up-reduction is the carrier map of some triangulation $K$ of $P$ followed by a posetal up-reduction $[K]\upred[L]$.

\begin{lemma}\label{triangupred}
    Let $f:U\to[L]$ be a face up-reduction of $P$ onto $Q$ via $L$.
    Then there exist a triangulation $K$ of $P$ and a posetal up-reduction
    $\tilde{f}:[K]\upred[L]$ with domain $c_K(U)$ such that the following triangle commutes:
    \[\begin{tikzcd}[ampersand replacement=\&]
	U \&\& {[L]} \\
	\& {[K]}
	\arrow["f", from=1-1, to=1-3]
	\arrow["{c_K}"', from=1-1, to=2-2]
	\arrow["{\tilde f}"', from=2-2, to=1-3]
    \end{tikzcd}\]
\end{lemma}
\begin{proof}
    Note that $[L]$ is a \textbf{finite} poset and that $\set{f^\gets(l):l\in [L]}$ is a collection of polyhedral subsets of $P$.
    By Lemma \ref{simtriang}, we may extract a triangulation $K$ of $P$ compatible with all of them and with $U$.

    Now, recall that each point $p\in P$ lies in the relative interior of its carrier $\sigma_p=c_K(p)$.
    Since $K$ triangulates every fiber of $f$,
    $f$ is constant on $\RelInt(\sigma)$ for each $\sigma\in c_K(U)$,
    which allows us to define $\tilde{f}(\sigma_p)=f(p)$.
    The domain $c_K(U)$ is an up-set by Lemma \ref{upsetsopen}, since $|c_K(U)|=U$ is open;
    $\tilde{f}$ is surjective because $f$ is,
    and continuity and openness of $f$ give $\tilde{f}({\uparrow}\sigma_p)={\uparrow} f(p)$.
\end{proof}

Recall the standard fact that up-reductions preserve validity, in contrapositive form.
Since polyhedral semantics only allows polyhedral evaluations, the maps involved need to be polyhedral.
\begin{lemma}[Refutation along polyhedral maps]\label{refute}
    Let $P$ be a compact polyhedron, $U\subseteq P$ an open polyhedral subset,
    $Y$ a finite poset, and $f:U\to Y$ an open continuous surjection
    such that $f^\gets(w)\in\Sub(P)$ for every $w\in Y$ (e.g.\ $f$ is a face up-reduction).
    If $Y\not\models \varphi$, then $P\not\models\varphi$ as well.
\end{lemma}
\begin{proof}
    Let $\mu:X\to\Pp(Y)$ be a valuation and $y\in Y$ such that $Y,y\not\models\varphi$.
    Define an evaluation on $P$ by $\nu_P(x):=f^\gets(\mu(x))$ for every propositional variable $x$;
    $\nu_P(x)$ is a polyhedral subset of $P$ because $Y$ is finite and $\Sub(P)$ is a Boolean algebra (Proposition \ref{subBA}).

    We first show, by induction, that $\shet{\varphi}_{\nu_P}\cap U=f^\gets(\shet{\varphi}_\mu)$ for every formula $\varphi$.
    The Boolean cases are immediate.
    For the diamond, recall that since $U$ is open,
    $\Cl(A)\cap U=\Cl(A\cap U)\cap U$ for every $A\subseteq P$,
    and that since $f$ is open and continuous,
    $f^\gets(\Cl(B))=\Cl(f^\gets(B))\cap U$ for every $B\subseteq Y$ (see \cite{Gabelaia2001ModalDI}).
    Hence
    \[\shet{\d\varphi}_{\nu_P}\cap U=\Cl(\shet{\varphi}_{\nu_P}\cap U)\cap U=\Cl(f^\gets(\shet{\varphi}_\mu))\cap U=f^\gets(\Cl(\shet{\varphi}_\mu))=f^\gets(\shet{\d\varphi}_\mu).\]
    Finally, since $f$ is surjective, we may pick $x\in U$ with $f(x)=y$: then $x\notin\shet{\varphi}_{\nu_P}$, i.e.
    $P,x\not\models\varphi$.
\end{proof}

\begin{proposition}[Polyhedral Jankov-Fine]\label{polyJF}
    Let $P$ be a compact polyhedron and $U$ a finite rooted poset.
    Then $P\not\models\chi(U)$ if and only if there exist an open polyhedral subset $V\subseteq P$
    and an open continuous surjection $f:V\to U$ with $f^\gets(u)\in\Sub(P)$ for every $u\in U$.
\end{proposition}
\begin{proof}
    ($\Leftarrow$) By Theorem \ref{JF}, $U\not\models\chi(U)$; apply Lemma \ref{refute}.

    ($\Rightarrow$) By Corollary \ref{logintersection} there is $K\in\Tr(P)$ with $[K]\not\models\chi(U)$,
    so by Theorem \ref{JF} there is a posetal up-reduction $g:[K]\upred U$ with domain an up-set $D$.
    Let $V:=c_K^\gets(D)$, which is open by Lemma \ref{upsetsopen} and polyhedral, and let $f:=g\circ \restr{c_K}{V}$.
    The carrier map restricts to an open continuous surjection $V\to D$ (Proposition \ref{carrierfupred}),
    and $g$, a surjective p-morphism of finite posets, is open and continuous for the upper Alexandrov topologies;
    hence $f$ is an open continuous surjection.
    Its fibers $f^\gets(u)=c_K^\gets(g^\gets(u))$ are unions of relative interiors of faces of $K$, hence polyhedral.
\end{proof}

\subsection{Independence of the triangulation}
We now show that our construction does not depend on the triangulation but can be computed on it.
This means that any triangulation works to run the method.

\begin{lemma}[Any triangulation]\label{anytriang}
    If $P$ face up-reduces to $Q$ via a triangulation $L$ of $Q$, with domain $U\subseteq P$,
    and $L'$ is another triangulation of $Q$,
    then $P$ face up-reduces to $Q$ via $L'$ as well, with the same open polyhedral domain $U$.
\end{lemma}
\begin{proof}
    Let $f:U\to[L]$ be the face up-reduction.
    By Lemma \ref{triangupred}, $f=\tilde{f}\circ c_K$ for a triangulation $K$ of $P$ and a posetal up-reduction $\tilde{f}:[K]\upred[L]$.

    Let $M$ be a common subdivision of $L$ and $L'$ (see \cite{PLTopology}).
    By Lemma \ref{extension} and Proposition \ref{extensionsurj}, there exist a subdivision $K'$ of $K$ and a posetal up-reduction $h:[K']\upred[M]$
    with domain $\pi^{\gets}(c_K(U))$, where $\pi:[K']\to[K]$ is the subdivision map.
    This domain is $c_{K'}(U)$: since $\RelInt(\tau)\subseteq\RelInt(\pi(\tau))$ for every face $\tau$ of $K'$,
    we have $\RelInt(\tau)\subseteq U$ if and only if $\pi(\tau)\in c_K(U)$.
    Composing with the surjective p-morphism $r:[M]\twoheadrightarrow[L']$ \rev{of Lemma~\ref{subpm}},
    we obtain a posetal up-reduction $r\circ h:[K']\upred[L']$.

    Then $g:=r\circ h\circ c_{K'}:U\to[L']$ is an open continuous surjection,
    as a composite of such maps, and its fibers are unions of relative interiors of faces of $K'$, hence polyhedral.
    Thus $g$ is a face up-reduction of $P$ onto $Q$ via $L'$.
\end{proof}

Therefore a face up-reduction via one triangulation of $Q$ gives a face up-reduction via any other triangulation of $Q$, with the same domain.

{\revcolor
\begin{corollary}[Preservation of validity]\label{refutepoly}
    Let $P,Q$ be compact polyhedra. If $P\fupred Q$, then
    \[
        \Log(P)\subseteq\Log(Q).
    \]
    In particular, the same conclusion holds if $P\upred Q$.
\end{corollary}
\begin{proof}
    Suppose $P\fupred Q$ and $Q\not\models\varphi$.
    By Corollary~\ref{logintersection}, there exists
    $L\in\Tr(Q)$ such that $[L]\not\models\varphi$.
    By Lemma~\ref{anytriang}, $P$ face up-reduces to $Q$
    via $L$, so Lemma~\ref{refute} yields
    $P\not\models\varphi$.

    The second assertion follows from Corollary~\ref{fupred}.
\end{proof}

Thus every modally definable class of compact polyhedra is
closed under face up-reductions. We now show that, together
with closure under finite disjoint unions, this property
characterizes modal definability.
}

%% file: Sections/3.tex
\section{Goldblatt--Thomason for compact polyhedra}\label{sec:gtkp}
\begin{theorem}[GTKP]\label{GTKP}
    A class of compact polyhedra $\C$ is modally definable if and only if it is closed under finite disjoint unions and face up-reductions, i.e.,
    \begin{enumerate}[(I)]
        \item if $P,Q\in \C$, then $P\sqcup Q\in \C$;
        \item if $P\in \C$ and $P\fupred X$, then $X\in \C$.
    \end{enumerate}
\end{theorem}
\begin{proof}[$(\Rightarrow)$]\rev{
Let $\C=\Pol(\Gamma)$ for some set of formulas $\Gamma$.

(I) Since evaluations on $P\sqcup Q$ correspond bijectively
to pairs of evaluations on $P$ and $Q$, and closure is
computed componentwise, we have
\[
    \Log(P\sqcup Q)=\Log(P)\cap\Log(Q).
\]
Hence $P,Q\in\C$ implies $P\sqcup Q\in\C$.

(II) Suppose $P\in\C$ and $P\fupred X$.
By Corollary~\ref{refutepoly},
\[
    \Gamma\subseteq\Log(P)\subseteq\Log(X),
\]
whence $X\in\C$.}
\end{proof}
\begin{proof}[Proof ($\impliedby$)]
    Let $\C$ be a class of polyhedra closed under (I) and (II);
    call $L:=\Log(\C)$ and $\C'=\Pol(L)$.

    \rev{By Lemma~\ref{logpol}, $\C\subseteq\C'$. For the reverse inclusion,
    take $X\in\C'$. Then $X\models L$. Now choose $K\in\Tr(X)$ with vertices $v_1,\ldots,v_m$.
    The map}
    {\revcolor
    \[q:\bigsqcup_i({\uparrow}v_i)\twoheadrightarrow[K],\qquad (i,\sigma)\longmapsto \sigma,\]
    is a surjective p-morphism. Indeed, each face contains a vertex, and $q$
    maps the up-set of $(i,\sigma)$ isomorphically onto $\uparrow\!\sigma$.}

    Consider $\chi_i:=\chi({\uparrow} v_i)$,
    the Jankov-Fine formula for the (rooted) subposet ${\uparrow} v_i$: \rev{since every finite rooted poset refutes its own characteristic formula,}
    we have $({\uparrow} v_i)\not\models \chi_i$,
    and since each $({\uparrow} v_i)$ is a generated subframe of $[K]$
    we know that $[K]$ refutes all $\chi_i$ as well.

    The carrier map $c_K:X\to[K]$ is a face up-reduction of $X$ onto itself via $K$ (Proposition \ref{carrierfupred}),
    so by Lemma \ref{refute} $X$ refutes all $\chi_i$ too.
    This means that none of the $\chi_i$ belong to $L$: if they did $X$ wouldn't refute them;
    so for each $\chi_i$ there exists some $P_i\in \C$ such that $P_i$ refutes $\chi_i$,
    and thus, by Proposition \ref{polyJF}, there exist an open polyhedral subset $U_i\subseteq P_i$
    and an open continuous surjection $f_i:U_i\to{\uparrow} v_i$ with polyhedral fibers.

    It follows that the disjoint union $P:=\bigsqcup_i P_i$, a compact polyhedron, admits the open continuous surjection
    \[\bigsqcup_i f_i:\bigsqcup_i U_i\to\bigsqcup_i({\uparrow} v_i)\]
    with polyhedral fibers, defined on the open polyhedral subset $\bigsqcup_i U_i$ of $P$.
    The p-morphism $q:\bigsqcup_i({\uparrow} v_i)\twoheadrightarrow [K]$ is monotone and has the back property, so it is continuous and open for the upper Alexandrov topologies.
    Hence $q\circ\bigsqcup_i f_i$ is an open continuous surjection onto $[K]$, whose fibers are finite unions of polyhedral subsets, hence polyhedral (Proposition \ref{subBA}):
    it is a face up-reduction $P\fupred X$ via $K$.

    By (I), $P$ is a disjoint union of elements of $\C$, thus an element of $\C$, and by (II),
    $X$ is a face up-reduction of a member of $\C$, thus an element of $\C$.
\end{proof}

Since all polyhedral up-reductions yield face up-reductions, we can produce the following corollary:
\begin{corollary}\label{polycor}
    A modally definable class of compact polyhedra is closed under finite disjoint unions and polyhedral up-reductions.
\end{corollary}
\begin{proof}
    This follows from Theorem \ref{GTKP} and Corollary \ref{fupred}: if $f:P\upred Q$ is a polyhedral up-reduction,
    then there exists a face up-reduction $P\fupred Q$ by composing with the carrier map $c_L:Q\to[L]$ of any triangulation $L$ of $Q$.
\end{proof}

%% file: Sections/4.tex
{\revcolor
\section{Applications}\label{sec:applications}

Consider a closed interval and a circle. Every point of the circle has
a neighbourhood that looks like a neighbourhood of an interior point of
the interval. At the endpoints of the interval the situation is different.
Can a modal formula detect the presence of these endpoints? What if we
join three intervals at a common endpoint instead?

We shall see that the interval and the circle have exactly the same
modal logic, whereas the third space can be distinguished from both by
a single formula. In dimension one the maximum number of branches meeting at a point
turns out to be decisive. In higher dimensions the same questions lead us to
consider how simplices meet along a common face and, ultimately, to ask
how much of the local structure of a manifold can be expressed in the
modal language.

\subsection{Modal closure and locality}\label{sec:locality}

Suppose we wish to show that a class $\C$ of compact polyhedra is not
modally definable. By Theorem~\ref{GTKP} it suffices to find a single
counterexample to one of the two closure conditions. Often the same
argument tells us considerably more. It identifies all the polyhedra
that we would have to admit if we were to describe $\C$ by means of
the modal formulas valid on its members.

We call the class of these polyhedra the \textbf{modal closure} of $\C$
and denote it by
\[
    \widehat{\C}:=\Pol(\Log(\C)).
\]
By Lemma~\ref{logpol}, this is the smallest modally definable class
containing $\C$. We write $\widehat P$ for the modal closure of $\{P\}$.
Thus $X\in\widehat P$ means that $X\models\Log(P)$.

The proof of Theorem~\ref{GTKP} allows us to test membership in
$\widehat{\C}$ locally, around each vertex. The
different vertices of $X$ may be accounted for by different members
of $\C$, with no compatibility required on the overlaps.

\begin{lemma}[Local test for modal closure]\label{localtest}
    Fix a triangulation $K$ of $X$. Then $X\in\widehat{\C}$ if and only if,
    for each vertex $v$ of $K$, there are $P_v\in\C$ and a triangulation
    $L_v$ of $P_v$ such that $[L_v]\upred{\uparrow}v$.
\end{lemma}
\begin{proof}
    Each ${\uparrow} v$ is a generated subframe of $[K]$, so its
    characteristic formula fails on $X$. If $X\in\widehat{\C}$, it
    must fail on some $P_v\in\C$. Corollary~\ref{logintersection} and
    Theorem~\ref{JF} give the required up-reduction.

    Conversely, compose the up-reductions with the respective carrier
    maps. Since the up-sets ${\uparrow} v$ cover $[K]$, the disjoint union
    of these maps gives a face up-reduction $\bigsqcup_v P_v\fupred X$,
    as in the proof of Theorem~\ref{GTKP}. Hence $X\in\widehat{\C}$.
\end{proof}

The local test has a particularly simple geometric interpretation.
The \textbf{open star} of a vertex $v$ is $|{\uparrow}v|$, the union
of the relative interiors of the simplices containing $v$. The
\textbf{closed star} $\operatorname{St}_K(v)$ is the subcomplex
obtained by taking these simplices together with all their faces.
Thus, in the face poset of $K$,
\[
    [\operatorname{St}_K(v)]={\downarrow}({\uparrow}v).
\]
Since realization preserves closure (Proposition~\ref{realization}),
\[
    |\operatorname{St}_K(v)|
    =|{\downarrow}({\uparrow}v)|
    =\Cl(|{\uparrow}v|).
\]
In particular, passing to the closed star gives us a compact polyhedron
while leaving the entire up-set of $v$ intact.

\begin{corollary}[Locality]\label{locality}
    If every closed vertex star of some triangulation of $X$ belongs
    to a modally definable class $\C$, then $X\in\C$.
\end{corollary}
\begin{proof}
    Take $P_v=|\operatorname{St}_K(v)|$ in Lemma~\ref{localtest}.
    The identity map on ${\uparrow} v$ gives the required up-reduction.
\end{proof}

For example, the closed vertex stars of a triangulated circle are
intervals. Thus a modally definable class containing all closed intervals
must contain the circle, however many intervals we use to triangulate it.
The same reasoning applies to contractibility in every dimension.

\begin{corollary}\label{contractibleclosure}
    The modal closure of the class of contractible compact polyhedra
    is $\Plhdr$.
\end{corollary}
\begin{proof}
    Every closed vertex star is a cone with apex the given vertex,
    hence contractible. Apply Corollary~\ref{locality}.
\end{proof}

Contractibility already fails to be preserved under disjoint unions.
One might therefore try requiring each (connected) component to be contractible.
The corollary explains why this change does not help. Every formula valid
on the resulting class is valid on \emph{all} compact polyhedra. Hence componentwise contractibility is not modally definable.

At the other extreme, we may ask what a modally definable class must
contain as soon as it contains anything at all.

\begin{corollary}\label{pointtrick}
    Every nonempty modally definable class contains every finite
    nonempty set of points.
\end{corollary}
\begin{proof}
    The constant map onto a point is a face up-reduction. Now take
    finite disjoint unions and apply Theorem~\ref{GTKP}.
\end{proof}

This rules out connectedness as well as any positive lower bound on
dimension. Upper bounds on dimension behave quite differently.

\subsection{Dimension, purity and embeddability}\label{sec:dimension}

In a triangulation, dimension can be read off from the lengths of chains
of faces. This gives the familiar correspondence between geometric
dimension and modal depth bounds (see \cite{DBLP,Dekker}). We recall
the argument in the notation of this paper. Let $\mathcal D_n$ be the
class of compact polyhedra of dimension at most $n$, and write
$\mathrm{Bd}_n:=\chi(C_{n+2})$, where $C_{n+2}$ is the chain with
$n+2$ elements.

\begin{proposition}[Bounded dimension]\label{bdddim}
    For $n\geq 0$, $\mathcal D_n=\Pol(\{\mathrm{Bd}_n\})$.
\end{proposition}
\begin{proof}
    We first observe that a finite poset $F$ admits a posetal
    up-reduction onto the $k$-element chain $C_k$ if and only if
    it contains a chain of $k$ elements.

    Indeed, one direction follows immediately from the back
    condition, which allows us to lift chains along p-morphisms.

    Conversely, suppose that $F$ contains a chain of $k$ elements.
    For each $x\in F$, let $d(x)$ be the maximum number of strict
    steps in a chain starting at $x$.
    Observe that along any longest chain starting at $x$,
    the values of $d$ decrease successively by one, from
    $d(x)$ to $0$.

    In particular, there exists a point $w$ with $d(w)=k-1$.
    Writing $C_k=\{0<1<\cdots<k-1\}$, define
    \[
        f\colon{\uparrow}w\longrightarrow C_k,
        \qquad x\longmapsto k-1-d(x).
    \]
    Clearly, $f$ is monotone. Moreover, by the observation above,
    a longest chain starting at any $x\geq w$ is mapped onto
    the entire chain above $f(x)$. Thus $f$ satisfies the back
    condition and is surjective, since $f(w)=0$.

    Now let $P$ be a compact polyhedron and $K$ a triangulation
    of $P$. Since the longest chains in $[K]$ have $\dim P+1$
    elements, Theorem~\ref{JF} gives
    \[
        [K]\models\mathrm{Bd}_n
        \quad\Longleftrightarrow\quad
        \dim P\leq n.
    \]
    The result follows by Corollary~\ref{logintersection}.
\end{proof}

A bound on the length of chains says little about how the dimension
varies from point to point. A triangle with
a segment attached at one vertex has dimension two, yet points in the
interior of the segment have one-dimensional neighbourhoods. A
polyhedron is \textbf{pure of dimension $n$} if every maximal simplex
of a triangulation has dimension $n$. This condition is independent of
the triangulation, as is seen by passing to a common subdivision.

Corollary~\ref{pointtrick} rules out the definability of purity in any
fixed positive dimension. The next proposition says exactly how
much of this requirement survives passage to the modal closure.

\begin{proposition}[Purity]\label{purity}
    The modal closure of the class of pure $n$-dimensional compact
    polyhedra is $\mathcal D_n$.
\end{proposition}
\begin{proof}
    Let $K$ triangulate $P\in\mathcal D_n$. Enlarge each maximal
    simplex $\sigma$ of dimension less than $n$ to an $n$-simplex,
    using fresh vertices for each $\sigma$ in a larger ambient space.
    The resulting complex $L$ is pure.

    Fix the old faces and send every new face to the maximal simplex
    $\sigma$ over which it was added. This monotone map $[L]\to[K]$
    is a surjective p-morphism. An old face retains all its old cofaces,
    while a new face maps to a maximal face. Composing with $c_L$
    gives $|L|\fupred P$. The other inclusion follows from
    Proposition~\ref{bdddim}.
\end{proof}

In our example, we simply add a second triangle along the attached
segment. The two triangles now meet at a vertex, and all new faces
map to the segment. In general the classes of pure $n$-dimensional
polyhedra, of polyhedra of dimension exactly $n$, and of polyhedra of
dimension at most $n$ have the same logic. Allowing the pure dimension
to vary from component to component therefore gives a class whose
modal closure is $\Plhdr$.

Dimension also enters the question of embeddability. Every vertex star
of a graph is planar, yet a graph assembled from such stars need not be.
The obstruction here lies in fitting the local embeddings together.
There is a higher-dimensional version of precisely this phenomenon.

\begin{proposition}[Embeddability]\label{embeddability}
    For $n\geq1$, the class of compact polyhedra embeddable in
    $\R^{2n}$ is not modally definable.
\end{proposition}
\begin{proof}
    The base of each closed vertex star of an $n$-dimensional complex
    embeds in $\R^{2n-1}$ by general position, since it has dimension
    at most $n-1$. Coning in one extra dimension embeds the star in
    $\R^{2n}$. Yet the $n$-skeleton of the $(2n+2)$-simplex does not
    embed in $\R^{2n}$ by the van Kampen--Flores theorem
    \cite{vanKampen1933,Flores1933,Matousek2003}. Apply
    Corollary~\ref{locality}.
\end{proof}

For $n=1$ the example is the complete graph $K_5$. In fact, the proof
shows that among polyhedra of dimension at most $n$, those embeddable
in $\R^{2n}$ have modal closure $\mathcal D_n$. In particular, the planar
graphs have the same logic as all graphs. We next determine how far we
can restrict the class of graphs before its logic changes.

\subsection{Branching and the classification of graphs}\label{sec:graphs}

Return to the three intervals joined at a common endpoint. The up-set
of this vertex consists of a root with three incomparable successors.
More generally, write $F_k$ for the \textbf{$k$-fork}, a root with $k$
incomparable leaves. The characteristic formula $\chi(F_k)$ has a
geometric interpretation that makes sense in arbitrary dimension.

To see this, consider all the ways in which a face $\sigma$ of $K$
can be extended to a larger face. The parts added to $\sigma$ form
its \textbf{link} $\operatorname{lk}_K(\sigma)$. More precisely, the
link consists of the faces disjoint from $\sigma$ that together with
$\sigma$ span a simplex of $K$. Taking the face opposite $\sigma$ gives
an isomorphism
\[
    {\uparrow}\sigma\setminus\{\sigma\}\ \cong\
    [\operatorname{lk}_K(\sigma)].
\]
Thus the connected components of the link correspond to the components
of the comparability graph of the strict upper cone. These are exactly
the parts of the cone that can be sent independently to different leaves
of a fork.

\begin{proposition}[Bounded branching]\label{branching}
    For $k\geq2$, a compact polyhedron $P$ validates $\chi(F_k)$ if and
    only if every face link in every triangulation of $P$ has fewer than
    $k$ components. For $k\geq3$, it suffices to check one triangulation.
\end{proposition}
\begin{proof}
    By Corollary~\ref{logintersection} and Theorem~\ref{JF}, failure of
    $\chi(F_k)$ amounts to an up-reduction $[K]\upred F_k$ for some
    $K\in\Tr(P)$. Choose a maximal preimage of the root. Its strict
    cofaces map onto the leaves, with comparable cofaces going to the
    same leaf. Conversely, given a link with at least $k$ components,
    map its components onto the leaves and the face itself to the root.

    Under subdivision, a face and its carrier have PL-homeomorphic
    links if their dimensions agree. Otherwise the new link is an
    iterated suspension of the old one \cite{PLTopology}. In this case the new link is connected,
    unless the carrier is maximal and the dimension drops by one,
    in which case the new link consists of two points. Since each old face has a subdividing face
    of the same dimension, the bound for $k\geq3$ passes both ways
    through a common subdivision.
\end{proof}

The exception at $k=2$ is instructive. In a segment triangulated by
one edge both vertex links are singletons. Subdivide at the midpoint
and the new vertex has a two-point link. The same thing happens in
any positive dimension. Subdividing a maximal simplex of positive
dimension by coning from an interior point creates a face of codimension
one shared by exactly two new maximal simplices. Consequently,
$\chi(F_2)$ alone defines $\mathcal D_0$.

By a \textbf{graph} we mean a compact polyhedron of dimension at most
one. The \textbf{degree} of a point is the number of points in its link
in any triangulation having it as a vertex. In particular, an interior
point of an edge has degree two, whether or not we have marked it as
a vertex. Write $\mathcal G=\mathcal D_1$ and let $\mathcal G_n$ consist
of the graphs in which every point has degree at most $n$.

\begin{corollary}\label{branchingcor}
    For $n\geq1$,
    $\mathcal G_n=\Pol(\{\mathrm{Bd}_1,\chi(F_{n+1})\})$.
\end{corollary}
\begin{proof}
    The link of an edge is empty and that of a vertex $v$ consists of
    $\deg(v)$ isolated points. Apply Propositions~\ref{bdddim}
    and~\ref{branching}.
\end{proof}

We have $\mathcal G_0=\mathcal G_1=\mathcal D_0$, since every graph
containing an edge has points of degree two. The first larger class,
$\mathcal G_2$, consists of finite disjoint unions of points, closed
intervals and circles. Allowing degree three brings in all the trivalent
trees, but also nonplanar graphs such as $K_{3,3}$.

One might expect to be able to distinguish at least some of these
graphs by imposing further modal conditions. In fact the degree bounds
exhaust the possibilities. The following result is the geometric
counterpart of the classification of one-dimensional polyhedral modal
logics announced in \cite[Theorem~2]{GJKU19}. The $n$-fans of that
paper are our $n$-forks.

\begin{theorem}[Classification of graphs]\label{graphclassification}
    The nonempty modally definable classes of graphs form the chain
    \[
       \mathcal G_0\ \subsetneq\ \mathcal G_2\ \subsetneq\
       \mathcal G_3\ \subsetneq\ \cdots\ \subsetneq\ \mathcal G.
    \]
    In fact, if $G$ has maximum degree $m\geq2$, then
    $\widehat G=\mathcal G_m$ and $\Log(G)=\Log(F_m)$.
\end{theorem}
\begin{proof}
    Make a point of degree $m$ a vertex of a triangulation of $G$.
    Its up-set is $F_m$. In any triangulation of $X\in\mathcal G_m$,
    each vertex up-set is a p-morphic image of $F_m$. We simply merge
    leaves, or collapse the whole fork to a point. Lemma~\ref{localtest}
    gives $X\in\widehat G$, and Corollary~\ref{branchingcor} gives
    $\widehat G\subseteq\mathcal G_m$.

    The occurrence of $F_m$ as a vertex up-set gives
    $\Log(G)\subseteq\Log(F_m)$. Conversely, every formula valid on
    $F_m$ holds on all vertex up-sets of every triangulation of $G$.
    These cover the face poset, so apply Corollary~\ref{logintersection}.

    Now use Corollary~\ref{pointtrick}. A nonempty definable class
    consisting only of finite sets of points is $\mathcal G_0$.
    Otherwise it is $\mathcal G_m$ if the largest degree attained is
    $m$, and all of $\mathcal G$ if the degrees are unbounded.
    Stars with $m$ arms witness the strict inclusions.
\end{proof}

In particular, the three-armed star and the complete bipartite graph $K_{3,3}$ have the same logic. Both
generate $\mathcal G_3$ under modal closure. Varying the degree of
the central vertex gives the following consequence.

\begin{corollary}\label{forests}
    The modal closure of the class of trees is $\mathcal G$. For
    $n\geq2$ the modal closure of the trees of maximum degree at most
    $n$ is $\mathcal G_n$.
\end{corollary}
\begin{proof}
    Apply Theorem~\ref{graphclassification} to the star with $n$ arms,
    and then let $n$ vary.
\end{proof}

The same argument works for any class of graphs containing all trees.
For instance, one may allow some cycles but put a fixed upper bound on
the first Betti number of each component. Even among graphs of maximum
degree three, a chain of circles joined by bridges at distinct points
can have arbitrarily large first Betti number. Likewise, $K_{3,3}$ shows
that planarity is already inexpressible within $\mathcal G_3$. Both
examples work within every $\mathcal G_n$ for $n\geq3$. By contrast,
every member of $\mathcal G_2$ is planar and each of its components
has first Betti number at most one, although their sum is unbounded.

These examples concern the way a graph is put together globally.
There is a second limitation, already present in the local test.
Merging leaves of a fork preserves upper bounds on their number,
but it can change the parity of that number. This brings us back
to the interval and the circle.

\begin{corollary}\label{eulerian}
    The class of graphs in which every point has even degree is not
    modally definable.
\end{corollary}
\begin{proof}
    A circle and a closed interval both have maximum degree two,
    so both have logic $\Log(F_2)$ by Theorem~\ref{graphclassification}.
    Only the circle satisfies the stated condition.
\end{proof}

\subsection{Tame links, convex polyhedra and PL-manifolds}\label{sec:manifolds}

The members of $\mathcal G_2$ are precisely the compact PL-manifolds
of dimension at most one, if we allow boundary and components of
different dimensions. We adopt these conventions throughout this
subsection. How far does this description extend to higher dimensions?

It is helpful to think of the link of a vertex as the set of directions
in which we can move away from it while remaining in the polyhedron.
Indeed, intersecting the polyhedron with a sufficiently small sphere
centred at the vertex gives a copy of its link. For a higher-dimensional face $\sigma$, we are interested only
in directions leading away from $\sigma$, disregarding those
along the face itself. To this end, take a point $x$ in the
relative interior of $\sigma$ and intersect the polyhedron with
the affine subspace through $x$ of complementary dimension orthogonal to the affine hull
of $\sigma$. Intersecting this cross-section with a sufficiently
small sphere centred at $x$ gives a space homeomorphic to the
link of $\sigma$.

For example, cut a triangulated surface across an interior edge.
The two incident triangles give two directions, one on each side of
the edge. At a boundary edge there is only one. If we attach a third
triangle along an interior edge, we obtain a \emph{book with three
pages}. A transverse cut now gives three branches, just as at the
central vertex of a tripod. The link of the common edge in the book and the
link of the central vertex in the tripod both consist of three points.
Thus $\chi(F_3)$ fails by Proposition~\ref{branching}.

A related restriction occurs in the study of flat polygonal logics
\cite[Theorem~4]{GJKU19}. The subframe formula used there excludes the
poset obtained from our $F_3$ by adjoining a new least element.

Why should we look beyond the number of branches? Compare two segments
meeting at an endpoint with a triangle and a segment meeting at a single
vertex. In both cases removing the common vertex leaves two components.
In the first case the link consists of two points. In the second the
triangle contributes a whole interval of directions, while the segment
contributes an isolated point. The formula $\chi(F_3)$ allows both
configurations.

In a PL-manifold, every nonempty face link is a PL sphere or ball
\cite{PLTopology}. The only disconnected possibility is the
zero-dimensional sphere $S^0$, consisting of two points. This motivates
the following condition.

We call a link \textbf{tame} if it is empty, connected or consists
of exactly two points. Let $\mathcal N$ be the class of compact
polyhedra for which \emph{every face} of every triangulation has
a tame link, and put $\mathcal N_{\leq n}=\mathcal N\cap\mathcal D_n$.
It suffices to check one triangulation. Indeed, as in the proof of
Proposition~\ref{branching}, subdivision preserves the old links up to
PL-homeomorphism on faces of the same dimension as their carriers.
The remaining links are connected or consist of two points. Passing
to a common subdivision gives the assertion.

Figure~\ref{fig:tamecones} illustrates the distinction between a
tame link and a polyhedron belonging to $\mathcal N$. Read each
column from top to bottom. Joining every point of $X$ to a new vertex
$v$ gives the cone $v*X$, in which the link of $v$ is exactly $X$.

\begin{figure}[H]
\centering
\begin{tikzpicture}[black,x=1cm,y=1cm,line join=round,line cap=round,
  base/.style={draw=pastelblue,thick},
  sides/.style={draw=black},
  face/.style={fill=black,fill opacity=0.3},
  dot/.style={circle,inner sep=0pt,minimum size=2pt,fill=black},
  apex/.style={dot},
  spine/.style={draw=pastelred,thick}]
  \foreach \shiftx/\i/\titletext [count=\columnindex] in
    {0/a/Two points,3.16/b/Edge and point,6.32/c/Path,9.48/d/Tripod}{
    \begin{scope}[xshift=\shiftx cm]
      \node[font=\small] at (0,1.44) {(\i) \titletext};
      \coordinate (v) at (0,-2.58);
      \foreach \t in {0.76,-.94}{
        \coordinate (a) at (-1.03,\t+.14);
        \coordinate (b) at (0,\t);
        \coordinate (c) at (1.03,\t-.14);
        \coordinate (d) at (.93,\t-.88);
        \ifdim\t pt<0pt
          \ifnum\columnindex=1\relax
            \draw[sides] (a)--(v)--(c);
          \else
            \fill[face] (a)--(b)--(v)--cycle;
            \ifnum\columnindex=2\relax
              \draw[sides] (a)--(v)--(b) (v)--(c);
            \else
              \fill[face] (b)--(c)--(v)--cycle;
              \draw[sides] (a)--(v)--(c) (b)--(v);
              \ifnum\columnindex=4\relax
                \fill[face] (v)--(b)--(d)--cycle;
                \draw[sides] (v)--(d);
                \draw[spine] (b)--(v);
                \node[above=1pt] at (b) {$w$};
              \fi
            \fi
          \fi
        \fi
        \ifnum\columnindex=1\relax\else
          \draw[base] (a) -- (b);
          \ifnum\columnindex=2\relax\else
            \draw[base] (b)--(c);
          \fi
          \ifnum\columnindex=4\relax
            \draw[base] (b)--(d);
          \fi
        \fi
        \node[dot] at (a) {};
        \ifnum\columnindex=1\relax\else\node[dot] at (b) {};\fi
        \ifnum\columnindex=4\relax\node[dot] at (d) {};\fi
        \node[dot] at (c) {};
      }
      \node[apex,label=below:$v$] at (v) {};
    \end{scope}
  }
  \draw[gray,thin] (-1.37,-.42)--(10.85,-.42);
  \foreach \x in {0,6.32}
    \node at (\x,-3.57) {$\in\mathcal N$};
  \foreach \x in {3.16,9.48}
    \node at (\x,-3.57) {$\notin\mathcal N$};
\end{tikzpicture}
\caption{Four links $X$ (above) and their cones with apex $v$ (below).
In (b) the link of $v$ fails the test. In (d) the link of $v$ is
connected, but the link of the edge $vw$ consists of three points.}
\label{fig:tamecones}
\end{figure}
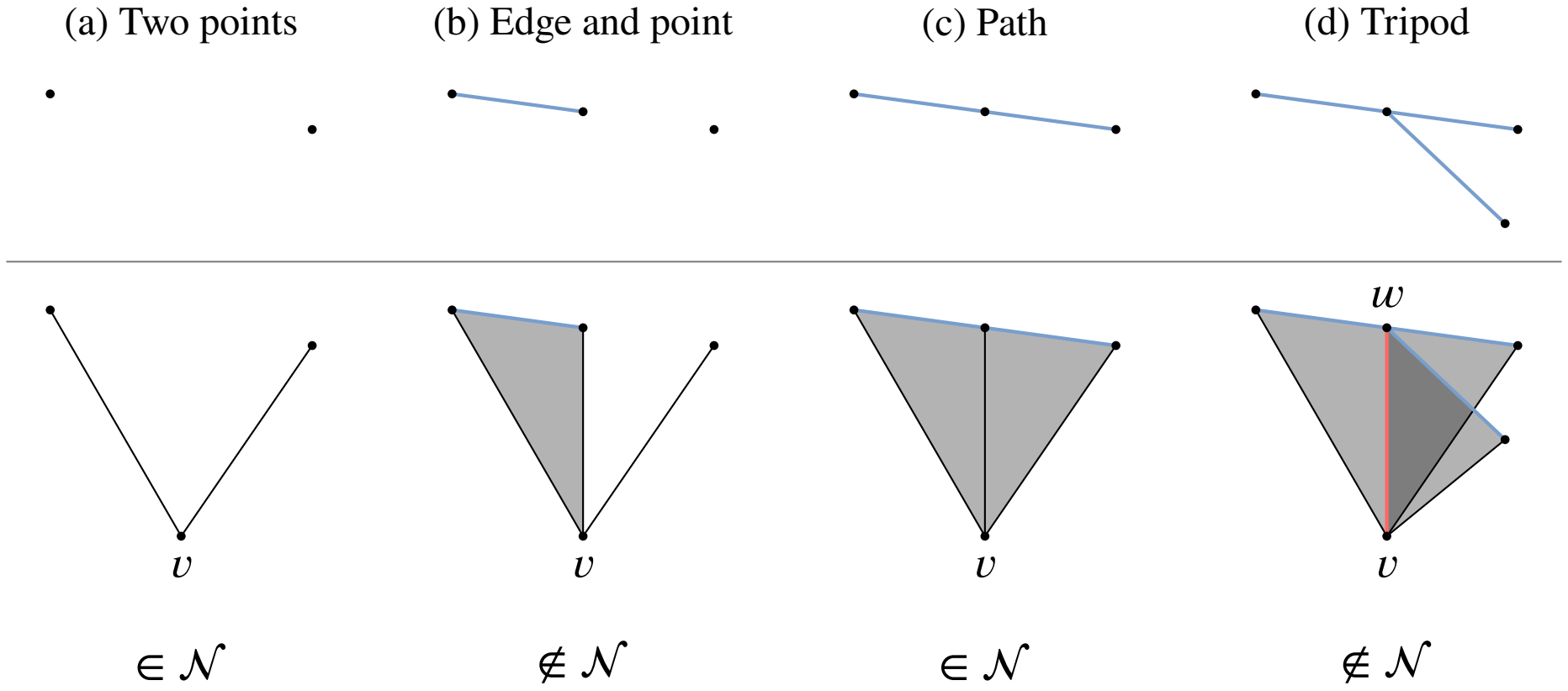

In (a) and (b) we recover the two examples above. Now compare (c)
and (d). In both, the link at $v$ is connected. In (c) we have a
disc triangulated by two triangles. In (d) we have
a book with three pages. Here \emph{all} vertex links are connected,
yet the link of the common edge $vw$ consists of three points, one
for each arm of the tripod.

More generally, for a nonempty compact polyhedron $X$ we have
\[
    v*X\in\mathcal N
    \quad\Longleftrightarrow\quad
    X\in\mathcal N\ \text{ and }\ 
    (X\text{ is connected or consists of two points}).
\]
Indeed, the last condition tests the apex. For each face $\sigma$
of the base, the link of $v*\sigma$ in the cone is the link of
$\sigma$ in the base. The link of $\sigma$ itself in the cone is
a cone on its old link, hence connected, and is just $\{v\}$ when
the old link is empty.

For a pure $n$-dimensional polyhedron the condition has a particularly
simple form. Each face of codimension one must lie in at most two
$n$-simplices, and every face of codimension at least two must have
connected link. Indeed, in the latter case purity ensures that each
component of the link has positive dimension. Two discs meeting at
a point interior to both illustrate why the second requirement is
needed. Every edge lies in at most two triangles, yet the link at the
common point is the disjoint union of two circles.

The two obstructions to tameness correspond to the posets $F_3$ and
$H$ in Figure~\ref{fig:forks}. The fork detects three or more components.
The longer arm of $H$ detects a strict inclusion of faces within one
component when another component is present. In Figure~\ref{fig:tamecones}(b)
the interval supplies the longer arm and the isolated point the shorter one.

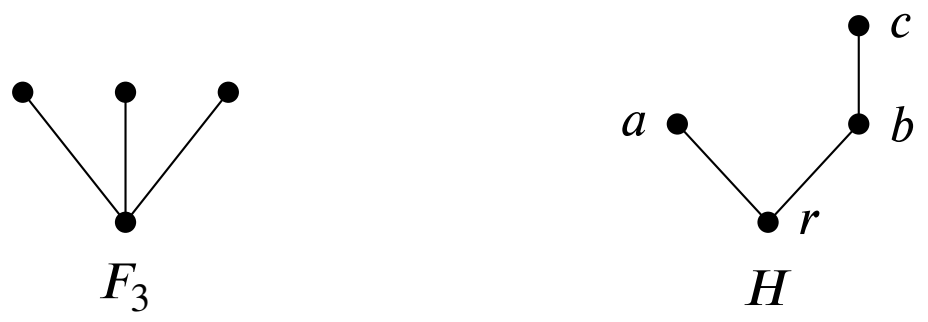
\begin{figure}[H]
\centering
\begin{tikzpicture}[black,pt/.style={circle,fill=black,inner sep=0pt,minimum size=4pt}]
  \draw (-.68,.86) -- (0,0) -- (0,.86) (0,0) -- (.68,.86);
  \draw (3.65,.65) -- (4.25,0) -- (4.85,.65) -- (4.85,1.30);
  \foreach \p in {(0,0),(-.68,.86),(0,.86),(.68,.86)} \node[pt] at \p {};
  \node[pt,label=left:$a$] at (3.65,.65) {};
  \node[pt,label=right:$r$] at (4.25,0) {};
  \node[pt,label=right:$b$] at (4.85,.65) {};
  \node[pt,label=right:$c$] at (4.85,1.30) {};
  \node at (0,-.43) {$F_3$};
  \node at (4.25,-.43) {$H$};
\end{tikzpicture}
\caption{The two finite posets characterizing tame links.}
\label{fig:forks}
\end{figure}

\begin{proposition}[Tame links]\label{tamelinks}
    Let $H$ have two arms $r<a$ and $r<b<c$, with no further
    comparabilities apart from those forced by transitivity. Then
    \[
       \mathcal N=\Pol(\{\chi(F_3),\chi(H)\}).
    \]
\end{proposition}
\begin{proof}
    In view of Proposition~\ref{branching}, it remains to deal with
    the second obstruction. In a disconnected link choose a nontrivial
    component. Send its maximal faces to $c$, its other faces to $b$
    and all remaining components to $a$. Sending the original face to
    $r$ gives a p-morphism of its up-set onto $H$.

    Conversely, choose a maximal preimage of $r$ under an up-reduction
    onto $H$. Its strict cofaces map onto the two separate arms,
    and a preimage of $b$ has a strict coface mapping to $c$. Thus the
    link is disconnected with a nontrivial component. Apply
    Theorem~\ref{JF} and Corollary~\ref{logintersection}
    (cf.~\cite[Lemma~7.3]{AdamDayEtAl2023}).
\end{proof}

So far we have used the local structure of a manifold to derive two
necessary conditions. In dimension two the links of vertices are
themselves graphs. We can therefore use the description of
$\mathcal G_2$ to go in the opposite direction.

\begin{corollary}\label{lowdimmanifolds}
    The compact PL-manifolds of dimension at most two form precisely
    the modally definable class $\mathcal N_{\leq2}$.
\end{corollary}
\begin{proof}
    We have seen that manifold links are tame. Conversely, in a
    triangulation of $P\in\mathcal N_{\leq2}$ each edge lies in at most
    two triangles. Hence every vertex link is a graph of maximum degree
    at most two. By tameness it is empty, a point, two points, a path
    or a circle. The open cones on these links give precisely the
    local models of PL-manifolds of dimension at most two, allowing
    boundary.
\end{proof}

In dimension three we can now produce many examples in $\mathcal N$
that are singular at a vertex. Take the cone over any connected compact
PL surface. Its base belongs to $\mathcal N$ by
Corollary~\ref{lowdimmanifolds}, so the cone belongs to $\mathcal N$
by the criterion above. Coning a sphere or a disc gives a $3$-ball.
Coning a torus gives a space which is a PL-manifold away from the
apex, but whose apex link is neither a PL sphere nor a PL ball. Thus if $T$ denotes a PL torus, then $v*T\in\mathcal N$ but $v*T$ is not a PL-manifold. 

It follows that for dimension $>2$ tameness no longer characterizes manifolds. Could some further modal
formula be valid on all compact PL-manifolds and fail on this cone?
It turns out that validity on the tetrahedron alone already implies
validity on the cone.

To see why, we recall the axiomatization of the modal logic of compact
convex polyhedra. Let $\Delta_n$ be the $n$-simplex. The logic of the
compact convex polyhedra of dimension at most $n$ is
\[
    \Log(\Delta_n)
    = S4.\mathrm{Grz}+\chi(F_3)+\chi(H)+\mathrm{Bd}_n,
    \qquad \mathrm{Bd}_n=\chi(C_{n+2}).
\]
Here $+$ denotes normal modal extension. For the modal formulation see
\cite[Notation~2.74, Proposition~3.19 and Theorem~3.20]{Dekker},
where height is measured by the number of points in a longest chain.

It is worth spelling out the connection with the intermediate logics
axiomatized in \cite[Theorems~5.1 and~5.2]{AdamDayEtAl2023}.
As observed in Section~\ref{subsec:semantics}, the open elements of
$\Sub(P)$ form the Heyting algebra of open polyhedral subsets of $P$.
Thus the G\"odel translation recovers the intermediate logic of a
class of polyhedra from its modal logic. Since the latter extends
$S4.\mathrm{Grz}$, the Blok--Esakia theorem determines it uniquely.

In particular, the extensions of $\mathrm{IPC}$ and $S4.\mathrm{Grz}$
by the respective characteristic formulas of a finite rooted poset $F$
correspond under this isomorphism. On either side we obtain the least
extension of the base logic that is not valid on $F$
\cite[Corollary~9.64, Theorem~9.66 and \S10.5]{ChagrovZakharyaschev1997}.
Thus without a dimension bound the logic of compact convex
polyhedra is $S4.\mathrm{Grz}+\chi(F_3)+\chi(H)$.

What interests us here is the geometric meaning of these axioms.
We have already identified the condition imposed by each of them,
so we can now read off the modal closure of a simplex.

\begin{proposition}[Modal closure of a simplex]\label{convexclosure}
    For every $n\geq0$,
    \[
       \widehat{\Delta_n}=\mathcal N_{\leq n}.
    \]
\end{proposition}
\begin{proof}
    Every compact polyhedron validates $S4.\mathrm{Grz}$. Thus
    \[
        \widehat{\Delta_n}
        =\Pol(\Log(\Delta_n))
        =\Pol(\{\chi(F_3),\chi(H),\mathrm{Bd}_n\}).
    \]
    The first two formulas define $\mathcal N$ by
    Proposition~\ref{tamelinks}, and the dimension bound gives
    $\mathcal D_n$ by Proposition~\ref{bdddim}.
\end{proof}

Consider the classes of compact convex polyhedra and of compact
PL-manifolds, both of dimension at most $n$. Each contains $\Delta_n$
and is contained in $\mathcal N_{\leq n}$. Thus both have modal closure
$\mathcal N_{\leq n}$ and logic $\Log(\Delta_n)$. Letting $n$ vary,
we obtain $\mathcal N$ as the modal closure of either class without
a dimension bound.

Having the same logic does not settle whether either class is itself
definable. For convexity there is a simple obstruction even if we
require it only componentwise. A straight segment can be bent into a
nonconvex broken line by a PL-homeomorphism, which preserves the logic
in both directions. For manifolds the answer depends on the dimension
bound.

\begin{corollary}\label{manifoldthreshold}
    The class of compact PL-manifolds of dimension at most $n$ is
    modally definable exactly when $n\leq2$. The class of all compact
    PL-manifolds is not modally definable.
\end{corollary}
\begin{proof}
    For $n\leq2$ intersect the class in Corollary~\ref{lowdimmanifolds}
    with $\mathcal D_n$. For $n\geq3$ the cone over the torus $v* T$ belongs to
    $\mathcal N_{\leq n}$, hence to the modal closure of the manifolds
    under consideration by Proposition~\ref{convexclosure}, but $v*T$ itself is not a manifold. The same
    example works without a dimension bound.
\end{proof}

\medskip
\noindent\textbf{What does the modal closure retain?} 
The examples in Table~\ref{tab:definability} illustrate two
closely related limitations of the modal language. The first is locality. The closed vertex stars of a triangulated circle are intervals, those of the graph $K_{3,3}$ are tripods, and those of a triangulated torus are discs. Yet the circle contains a cycle, $K_{3,3}$ is nonplanar, and the torus is not contractible.
In each case the closed vertex stars belong to the class in
question, while the whole space lies outside it.

One might hope that the modal language fares better when it
comes to properties that are themselves local. The example of the cone over the torus reveals a more subtle limitation.
Consider the sphere and the torus. Locally, the two surfaces look alike, and the difference between them lies in their global topology. Taking cones turns this global difference into a local one. The cone over the sphere is a $3$-ball, whereas the cone over the torus has a genuine singularity at its apex. Nevertheless, the two cones have exactly the same modal logic.

Thus a property may be local in the ambient polyhedron and
still depend on global features of its links which escape
detection by the modal language.

\begin{table}[H]
\caption{Modal definability among compact polyhedra. Manifolds may have
boundary and components of different dimensions.}
\label{tab:definability}
\centering
\small
\setlength{\tabcolsep}{4pt}
\newcommand{\gtktablecell}[1]{{\raggedright #1\par}}
\renewcommand{\arraystretch}{1.18}
\begin{tabular*}{\linewidth}{@{\extracolsep{\fill}}p{.343\linewidth}cp{.465\linewidth}@{}}
\hline
\textbf{Class} & \textbf{Definable?} & \textbf{Definition, closure or obstruction}\\[2pt]
\hline
\multicolumn{3}{@{}l}{\emph{Topology and dimension}}\\[2pt]
Connected polyhedra & No & Disjoint unions (\ref{pointtrick})\\
\gtktablecell{Each component contractible} & No &
Closure $\Plhdr$ (\ref{contractibleclosure})\\
Dimension at most $n$ & Yes & $\mathrm{Bd}_n$ (\ref{bdddim})\\
Pure dimension $n$, $n\geq1$ & No & Closure $\mathcal D_n$ (\ref{purity})\\
Embeddable in $\R^{2n}$, $n\geq1$ & No &
van Kampen--Flores (\ref{embeddability})\\[3pt]
\hline
\multicolumn{3}{@{}l}{\emph{Graphs}}\\[2pt]
Degree $\leq n$ ($n\geq1$) & Yes &
$\mathrm{Bd}_1$ and $\chi(F_{n+1})$ (\ref{branchingcor}, \ref{graphclassification})\\
Trees or forests & No & Both have closure $\mathcal G$ (\ref{forests})\\
Planar graphs & No & Closure $\mathcal G$ (\ref{embeddability}, \ref{forests})\\
Even degree everywhere & No &
Circle and interval agree (\ref{eulerian})\\[3pt]
\hline
\multicolumn{3}{@{}l}{\emph{Links, convexity and manifolds}}\\[2pt]
\gtktablecell{Fewer than $k$ components in each link, $k\geq2$} & Yes &
$\chi(F_k)$, all triangulations (\ref{branching})\\
Tame links & Yes & $\chi(F_3)$ and $\chi(H)$ (\ref{tamelinks})\\
Convex polyhedra & No & Closure $\mathcal N$ (\ref{convexclosure})\\
\gtktablecell{PL-manifolds of dimension $\leq n$, where $n\leq2$} & Yes &
$\mathrm{Bd}_n$, $\chi(F_3)$ and $\chi(H)$ (\ref{lowdimmanifolds})\\
\gtktablecell{PL-manifolds of dimension $\leq n$, where $n\geq3$} & No &
\gtktablecell{Closure $\mathcal N_{\leq n}$ contains the cone over a torus (\ref{manifoldthreshold})}\\
All PL-manifolds & No & Closure $\mathcal N$ (\ref{manifoldthreshold})\\
\hline
\end{tabular*}
\end{table}
}

%% file: Sections/5.tex
{\revcolor
\section{Open questions and further directions}\label{sec:open}

\subsection{Face and polyhedral up-reductions}
The cone over the torus also illustrates why the distinction between
the two notions of up-reduction matters for Theorem~\ref{GTKP}.
By Corollary~\ref{polycor}, every modally definable class is closed
under finite disjoint unions and \emph{polyhedral} up-reductions. The point
at issue is the sufficiency of these two conditions.

Let $v*T$ be the cone over a triangulated torus $T$. We have seen that
$v*T\in\mathcal N_{\leq3}=\widehat{\Delta_3}$. Applying the local test
of Lemma~\ref{localtest} to the singleton class $\{\Delta_3\}$ gives
a face up-reduction
\[
    \bigsqcup_{i=1}^{m}\Delta_3 \fupred v*T
\]
for some $m$. In this construction we can account for the up-set of
each vertex of $v*T$ separately, using a fresh copy of the tetrahedron
for each vertex.

To appreciate the difference between the two notions of
up-reduction, consider what happens at the apex. Let $K$ be
the cone triangulation of $v*T$ and suppose that a \textbf{face
up-reduction} via $K$ sends a point $x$ to the vertex $v$.
By openness, every neighbourhood of $x$ must contain points
mapped to each of the faces in ${\uparrow}v$. These faces,
however, are merely elements of the face poset. The map need
not specify a point within any of them.

Now suppose that a \textbf{polyhedral up-reduction} sends $x$ to $v$.
By openness, the image of every neighbourhood of $x$ must
contain a whole neighbourhood of $v$ in the cone. In particular,
it must contain a copy of the entire torus, obtained by taking
a cross-section of the cone sufficiently close to the apex.
Thus the global topology of the torus enters into the local
mapping problem at the apex.

We have a preliminary argument showing that no finite disjoint
union of tetrahedra admits a polyhedral up-reduction onto $v*T$.
We defer the details to a subsequent paper.

The significance of this separation for Theorem~\ref{GTKP}
is as follows. Let $\C$ be the class of all compact polyhedra
obtainable from finite disjoint unions of tetrahedra by
\emph{polyhedral} up-reductions. Since polyhedral up-reductions can
be composed and taken in disjoint union, $\C$ is closed under
both operations in question. On the other hand, the proposed
separation would give
\[
    \Delta_3\in\C
    \qquad\text{but}\qquad
    v*T\in\widehat{\Delta_3}\setminus\C.
\]
Consequently, $\C$ would fail to be modally definable,
showing that face up-reductions cannot be replaced by
polyhedral up-reductions in Theorem~\ref{GTKP}.

\subsection{Beyond compact polyhedra}
One reason for introducing face up-reductions was that an open
polyhedral subset of a compact polyhedron need no longer be compact.
It is natural to ask whether allowing such subsets from the outset
would bring us closer to the classical Goldblatt--Thomason theorem.
In particular, generated subframes would then have direct geometric
counterparts.

Two difficulties arise. The first concerns the passage from a poset
to its realization. The relative interior of a simplex of any dimension
is represented by a one-point up-set. Once we discard the other faces
of the ambient complex, even the dimension of the open set can no
longer be recovered from this poset. The second difficulty arises if
we try to recover the ambient space by taking the closure.
\begin{figure}[H]
  \centering
  \begin{tikzpicture}[scale=1]
  \coordinate (A) at (0.00, 0.00);
  \coordinate (B) at (0.00, 2.00);
  \coordinate (C) at (2.00, 0.00);
  \coordinate (D) at (0.00, 3.00);
  \coordinate (E) at (2.00, 1.00);
  \coordinate (F) at (2.00, 3.00);
  \coordinate (G) at (3.00, 1.01);
  \coordinate (H) at (4.00, 2.00);
  \coordinate (I) at (4.00, 0.00);
  \coordinate (J) at (6.00, 0.00);
  \coordinate (K) at (6.00, 2.00);

  \filldraw[dashed, fill=black, fill opacity=0.3] (A) -- (B) -- (C) -- cycle;
  \filldraw[dashed, fill=black, fill opacity=0.3] (D) -- (E) -- (F) -- cycle;
  \filldraw[dashed, fill=black, fill opacity=0.3] (H) -- (I) -- (J) -- cycle;
  \filldraw[dashed, fill=black, fill opacity=0.3] (H) -- (K) -- (J) -- cycle;
  \node[above, black] at (G) {$\simeq$};
\end{tikzpicture}
\end{figure}
In both pictures the dashed edges and their endpoints are deleted.
What remains in each case is the disjoint union of two open triangles.
The spaces are homeomorphic by a map affine on each component, yet the
closure on the left is disconnected and the closure on the right is a
square. Can one formulate an analogue of Theorem~\ref{GTKP} for open
polyhedral subsets independently of the ambient compact polyhedron?

A different extension would allow infinite simplicial complexes.
A natural first case is that of locally finite complexes, with
valuations given by Boolean combinations of subcomplexes on locally
finite subdivisions. For infinite frames the classical theorem brings
in reflection of ultrafilter extensions. Is there a geometric
interpretation of the ultrafilter extension of a face poset?

There is also a coalgebraic perspective on this question. Assigning
to each vertex the family of faces containing it presents an abstract
complex as a $\Pp\circ\Pp$-coalgebra. How does definability in this
setting compare with definability on the geometric realization?

\subsection{More expressive languages}
Finally, we may keep the spaces fixed and vary the language. Consider
again the failure of connectedness to be modally definable. A formula
evaluated at a point of a disjoint union cannot see what happens in
the other components. The universal modality \cite{GorankoPassy1992}
removes precisely this limitation.

For instance, writing $\left[\forall\right]$ for the universal modality, connectedness
is known to be expressible by
\[
    \left[\forall\right](p\to\Box p)\ \land\ \left[\forall\right](\neg p\to\Box\neg p)
    \ \longrightarrow\ (\left[\forall\right]p\lor \left[\forall\right]\neg p).
\]
The antecedent says that the truth set of $p$ is clopen. Since the
components of a compact polyhedron are themselves polyhedral, a
disconnection can always be witnessed by an admissible valuation.
What replaces the closure conditions of Theorem~\ref{GTKP} in this
language (cf.~\cite{Shehtman1999,TENCATE})? A related question arises
for the reachability modality of \cite{CianciaEtAl2016}, studied on
polyhedra in the context of geometric model checking \cite{DBLP}.
}